\documentclass{article}

\usepackage{amsmath}
\usepackage{amsthm}
\usepackage{amssymb}

\usepackage{color}
\usepackage{enumitem}
\usepackage{tikz-cd}

\usepackage{hyperref}
\usepackage{cleveref}

\usepackage{geometry}
\theoremstyle{plain}
\newtheorem{theorem}{Theorem}
\newtheorem*{thm}{Theorem}
\newtheorem{lemma}[theorem]{Lemma}
\newtheorem{proposition}[theorem]{Proposition}
\newtheorem{corollary}{Corollary}[theorem]
\theoremstyle{definition}
\newtheorem{example}{Example}
\newtheorem{definition}{Definition}

\theoremstyle{remark}
\newtheorem{remark}{Remark}

\newcommand{\kk}{\mathbf{k}}

\usepackage{algorithm}
\usepackage{algpseudocode}
\algdef{SE}[SUBALG]{Indent}{EndIndent}{}{\algorithmicend\ }%
\algtext*{Indent}
\algtext*{EndIndent}

\providecommand{\keywords}[1]
{
  \small	
  \textbf{Key Words } #1
  \normalsize
}

\providecommand{\class}[1]
{
  \small	
  \textbf{Mathematics Subject Classification 2020 } #1
  \normalsize
}

\title{Computing global $\operatorname{Ext}$ groups over noncommutative projective schemes}
\author{Guanyu Li}
\date{}

\AtEndDocument{%
\bibliographystyle{alpha}
\bibliography{references.bib}
}

\begin{document}

\maketitle

\begin{abstract}
We give algorithms for computing global $\operatorname{Ext}$ groups between bounded complexes of coherent sheaves on noncommutative projective schemes in the sense of Artin--Zhang.
Under suitable finiteness assumptions, we establish explicit truncation bounds that reduce the computation of global $\operatorname{Ext}$ groups to that of $\operatorname{Ext}$ groups over the corresponding homogeneous coordinate rings.
We apply the algorithms to compute sheaf cohomology and global $\operatorname{Ext}$ groups over several noncommutative projective schemes.
\end{abstract}

\keywords{Noncommutative projective schemes, global $\operatorname{Ext}$ groups, computational homological algebra.}
~\par

\class{Primary: 14A22, Secondary: 16E30, 16S38.}

\section{Introduction}\label{Sec_Intro}

The global $\operatorname{Ext}$ groups over a projective scheme $X=\operatorname{Proj}R$ are defined by taking an injective resolution of the second argument, and in practice, finding such a resolution is usually difficult.
A theorem of Gregory G. Smith \cite{S00} relates the global $\operatorname{Ext}$ groups over $X$ to the corresponding $\operatorname{Ext}$ groups over its homogeneous coordinate ring $R$, yielding an algorithm to carry out the computations.
Subsequently, this result was extended to the case of complexes (\cite{BDLS26}), giving an algorithm to compute $\operatorname{Ext}^*(\mathcal{F}^\bullet,\mathcal{G}^\bullet)$ for bounded complexes $\mathcal{F}^\bullet,\mathcal{G}^\bullet$ over $X$.

On the other hand, one can similarly define a \emph{noncommutative} projective scheme $X$ associated to a graded associative algebra $A$ (\cite{AZ94}), whose global $\operatorname{Ext}$ groups are defined in a similar manner via injective resolutions.
These $\operatorname{Ext}$ groups play an important role in the study of noncommutative algebraic geometry.
For instance, Mori and S. Paul Smith in \cite{MS01} develop an intersection theory for noncommutative projective spaces in terms of the Euler form defined by global $\operatorname{Ext}$ groups.
Noncommutative projective schemes have been studied extensively through categorical and geometric methods; however, effective computation of derived morphisms in $\operatorname{qgr}(A)$ remains largely undeveloped.
Inspired by the results in classical algebraic geometry, we generalize the algorithms in \cite{S00,BDLS26} for computing global $\operatorname{Ext}$ groups to the noncommutative setting.

The key observation underlying \cite{S00,BDLS26} is that the set $\operatorname{Hom}_X(\mathcal{F},\mathcal{G})$ can be identified with the degree $0$ part of $\operatorname{Hom}_R(F_{\geq r},G)$ for sufficiently large $r$, namely the set of degree $0$ graded $R$-linear maps from a sufficiently large truncation.
For example, when $F=R=\kk[x_0,\cdots,x_n]$ and $G=\mathfrak{m}$, both modules correspond to the structure sheaf $\mathcal{O}_X$.
Since a morphism from $\mathcal{O}_X$ is determined by the image of the unit global section and $\Gamma(X,\mathcal{O}_X)\cong\kk$, it follows that $\operatorname{Hom}_X(\mathcal{O}_X,\mathcal{O}_X)\cong\kk$.
Analogously, when $r\geq1$ we have $(\operatorname{Hom}_R(R_{\geq r},\mathfrak{m}))_0\cong\kk$; see \cite{S00} for details.
It follows that the group of sheaf homomorphisms can be recovered from the set of degree zero $R$-linear maps from an appropriate truncation, and this idea works for higher $\operatorname{Ext}$ groups as well.
In particular, we have

\begin{thm}[Theorem~\ref{Thm_Main}, Lemma~\ref{Lemma_Simplification}, Example~\ref{Example_ASG}]\label{Thm}
Let $A$ be a right Noetherian, connected graded $\kk$-algebra satisfying condition $\chi_1^\circ$ and $\chi^\circ(A_A)$, and $\operatorname{proj}A$ has cohomological dimension $d$.
Let $C^\bullet,D^\bullet$ be bounded complexes of finitely generated graded $A$-modules.
Assume the following inequality holds\footnote{Notation $\underline{a}_i(M),\overline{a}_i(M)$ can be found in Section~\ref{Sec_MinimalRes}.}:
\begin{equation*}
r\geq\max_{\substack{0\leq i\leq d+1\\
\inf(D^\bullet)\leq j\leq\min(m+1+\sup(C^\bullet),\sup(D^\bullet))}}
\{\overline{a}_i(D^j)\}+1-\min_{0\le i\leq d+1}\{\underline{a}_0(\operatorname{Ext}_A^i(\kk,A)^\vee)\}
\end{equation*}
then there is an isomorphism of graded $\kk$-vector spaces
\begin{equation*}
(\operatorname{Ext}^m_A(C^\bullet_{\geq r},D^\bullet))_{\geq0}\cong\bigoplus_{t\geq0}\operatorname{Ext}^m_X(\pi C^\bullet,\pi D^\bullet(t)).
\end{equation*}

In particular, if $A$ is AS regular, the following inequality
\begin{equation*}
r\geq\max\{\overline{a}_i(D^j)\,:\,\delta-\min(m-\inf(D^\bullet)+\sup(C^\bullet),d)-1\leq i\leq\delta,\inf(D^\bullet)\leq j\leq i+m-\delta+1+\sup(C^\bullet)\}-l+1,
\end{equation*}
suffices for the isomorphism where $\delta$ is the dimension and $l$ is the AS index.
\end{thm}

Although the ideas of the proof are largely parallel to those in \cite{S00,BDLS26}, in this noncommutative case, greater care is needed in the technical details to account for noncommutativity, particularly in Propositions~\ref{Prop_SheafExtToHom},~\ref{Prop_RingExtToHom},~\ref{Proposition_ChiCircConst} and~\ref{Proposition_LocalCohomologyBound}.
Our result recovers the main results in \cite{S00,BDLS26}, see Example~\ref{Example_CommSerreVBound} and~\ref{Example_ASG}.
Furthermore, our results reveal that the particularly simple form of the truncation bounds in \cite{S00,BDLS26} is a consequence of the AS–Gorenstein property of the ambient polynomial ring.

The theorem leads to algorithms that can be applied to compute the noncommutative projective cohomology of many interesting algebras, and we highlight some of the applications here:

In Example~\ref{Example_QuantumPlanePointModules} and Example~\ref{Example_Nonnormal}, we show that Algorithm~\ref{Alg_RHomASG} and~\ref{Alg_RHomDC} helps to calculate global Ext groups between point modules over different noncommutative projective schemes.
In particular, the loci of nonzero $\operatorname{Ext}$ are governed by the action induced by degree shift on the point-module parameters.
In Example~\ref{Example_Hypersurface}, we compute the geometric Euler characteristic of a hypersurface of quantum projective space cut out by a normal regular element.
In particular, we derive a Riemann-Roch type formula for a noncommutative plane curve that can be embedded into the quantum projective $2$-space.

In Example~\ref{Example_SklyaninAlg}, we compute the $\operatorname{Ext}$ groups over four-dimensional Sklyanin algebra, from a line module to a point module.
From the computation, we see that the vanishing of $\operatorname{Ext}^*$ is related to the relative position of the point and the secant line.
In Example~\ref{Example_FatPoint}, we compute the $\operatorname{Ext}$ groups from line modules to fat points on noncommutative quadrics arising from the homogenized enveloping algebra of $\mathfrak{sl}_2(\mathbb{C})$.
As a consequence, we recover the observation of S. Paul Smith and Van den Bergh \cite[\S~10.6]{SVdB13} that these fat points have self-intersection number $-2$.

There are also other interesting topics such as the study of noncommutative orthogonal decompositions, the cohomology of quantized Grassmannians, and the classification of noncommutative curves or surfaces using cohomology.
We leave further implementations of the algorithms to the readers and to future studies.

\subsection{Notations and conventions}

Throughout this paper, $\kk$ will denote a field.
An abelian category will always be linear in $\kk$.
Complexes are cohomologically graded unless specified separately.
For a complex $C^\bullet$, its lowest nontrivial index (may be $-\infty$) is denoted by $\inf(C^\bullet)$, and similarly $\sup(C^\bullet)$.
Given two complexes $X^\bullet,Y^\bullet$, the $\operatorname{Hom}$ construction can be made into a complex, where the differential on $\operatorname{Hom}^\bullet(X^\bullet,Y^\bullet)$ is given by
\begin{equation*}
Df=d_Y\circ f+(-1)^{n+k}f\circ d_X^{n-1},\quad f\in\operatorname{Hom}(X^n,Y^{n+k})
\end{equation*}
landing in $\operatorname{Hom}(X^n,Y^{n+k+1})\oplus\operatorname{Hom}(X^{n-1},Y^{n+k})$.

A graded $\kk$-algebra $A$ is an $\mathbb{N}$-graded algebra\footnote{It is shown in \cite[Proposition 2.5]{AZ94} that for our purpose this is enough. $\mathbb{Z}$-graded algebras are not necessary.}, where this grading is called \emph{internal grading} or \emph{projective grading}.
We say a graded algebra $A$ connected if $A_0=\kk$.
An $A$-module always means a right graded $A$-module.
For a graded $A$-module $M$, the shifted $A$-module $M(t)$ is defined by $M(t)_m=M_{m+t}$.
Given a graded $\kk$-algebra $A$, write $\operatorname{GrMod}(A)$ the full subcategory of graded right $A$-modules, and $\operatorname{Tor}(A)$ the full subcategory of torsion modules, and
\begin{equation*}
\pi:\operatorname{GrMod}(A)\to\operatorname{QGr}(A):=\operatorname{GrMod}(A)/\operatorname{Tor}(A)
\end{equation*}
for the resulting quotient category and quotient functor, where the quotient categories are formed with respect to degree-zero morphisms.
We also write $\operatorname{mod}(A)$, $\operatorname{grmod}(A)$, and $\operatorname{tor}(A)$ the full subcategories of finite right $A$-modules, of finite right graded modules, and of finite torsion modules, and $\operatorname{qgr}(A):=\operatorname{grmod}(A)/\operatorname{tor}(A)$ the resulting quotient category.
See also \cite[Proposition 2.5]{AZ94} for the Noetherian objects perspective.
$\operatorname{Hom}_A(-,-)$ is always $\operatorname{Hom}_{\operatorname{GrMod}(A)}(-,-)$.
There is a natural grading on $\operatorname{Hom}_A(M,N)$, with
\begin{equation*}
\operatorname{Hom}_A(M,N)_r:=\{f\in\operatorname{Hom}_A(M,N):
f(M_j)\subseteq N_{j+r}\text{ for every }j\}.
\end{equation*}

\section{Ample triple and a Serre type vanishing theorem}

In this section, we recall the basic definitions and properties of noncommutative projective schemes.
We also establish the basic setting and some Serre type vanishing theorems for the algorithm.

\begin{definition}[{\cite[4.2.1]{AZ94}}]
Let $X:=(\mathcal{A},\mathcal{O},s)$ be a triple where $\mathcal{A}$ is an abelian category, $\mathcal{O}$ is an object in $\mathcal{A}$ and $s$ is an autoequivalence of $\mathcal{A}$.
The triple $X$ is called \textit{ample} if
\begin{enumerate}
\item[(A1)] For every object $\mathcal{F}\in\mathcal{A}$, there exist \emph{positive} integers $b_1,\cdots,b_p$ and epimorphism $\bigoplus_{i=1}^ps^{-b_i}(\mathcal{O})\twoheadrightarrow\mathcal{F}$.
\item[(A2)] For every epimorphism $f:\mathcal{F}\to\mathcal{G}$ in $\mathcal{A}$, there exists an integer $N^0(f)$ such that for every $t\geq N^0(f)$, the induced map
\begin{equation*}
\operatorname{Hom}(\mathcal{O},s^t(\mathcal{F}))\to\operatorname{Hom}(\mathcal{O},s^t(\mathcal{G}))
\end{equation*}
is surjective.
\end{enumerate}

We denote by $\mathcal{F}(n):=s^n(\mathcal{F})$ for an integer $n\in\mathbb{Z}$.
\end{definition}

\begin{definition}[{\cite[Section 4]{AZ94}}]\label{Def_GlobalSecModuleStruct}
Given a triple $X:=(\mathcal{A},\mathcal{O},s)$ where $\mathcal{A}$ is an abelian category, $\mathcal{O}$ is an object in $\mathcal{A}$ and $s$ is an autoequivalence of $\mathcal{A}$, denote by
\begin{equation*}
\Gamma(X):=\bigoplus_{n\geq0}\operatorname{Hom}(\mathcal{O},\mathcal{O}(n))
\end{equation*}
the $\mathbb{N}$-graded algebra associated to $X$.

For any $\mathcal{F}\in\mathcal{A}$, we denote by
\begin{equation*}
\Gamma(\mathcal{F}):=\bigoplus_{n\in\mathbb{Z}}\operatorname{Hom}(\mathcal{O},\mathcal{F}(n)),
\end{equation*}
with multiplication given by
\begin{equation*}
a\cdot b:=s^j(a)\circ b\quad\text{and}\quad x\cdot a:=s^k(x)\circ a
\end{equation*}
for $a\in\operatorname{Hom}(\mathcal{O},\mathcal{O}(k)),b\in\operatorname{Hom}(\mathcal{O},\mathcal{O}(j)),x\in\operatorname{Hom}(\mathcal{O},\mathcal{F}(i))$.

In particular when $X=(\operatorname{QGr}(A),\pi(A),(1))$ for a graded $\kk$-algebra $A$, there is a canonical map $A\to\Gamma(X)$ given by the \emph{left} multiplication.
As a consequence, $\Gamma(\mathcal{F})$ is also a right $A$-module.
\end{definition}

Definition~\ref{Def_GlobalSecModuleStruct} gives a functor $\Gamma:\mathcal{A}\to\operatorname{GrMod}(\Gamma(X))$, and one usually considers the composition with the canonical quotient by torsion modules
\begin{equation*}
\mathcal{A}\xrightarrow{\Gamma}\operatorname{GrMod}(\Gamma(X))\xrightarrow{\pi}\operatorname{QGr}(\Gamma(X)).
\end{equation*}
Under additional finiteness condition, this composition gives an equivalence of categories to a specific subcategory:

\begin{theorem}[{\cite[Theorem 4.5]{AZ94}}]\label{Thm_AZReconstruction}
Suppose $X=(\mathcal{A},\mathcal{O},s)$ is an ample triple such that
\begin{enumerate}
\item[(H1)] $\mathcal{A}$ is
Noetherian,
\item[(H2)] $A_0:=\operatorname{Hom}(\mathcal{O},\mathcal{O})$ is a right Noetherian ring and $\operatorname{Hom}(\mathcal{O},\mathcal{F})$ is a finite $A_0$-module for all $\mathcal{F}\in\mathcal{A}$,
\end{enumerate}
then $\Gamma(X)$
is right Noetherian and there is an equivalence $\pi\Gamma:\mathcal{A}\simeq\operatorname{qgr}(\Gamma(X))$, under which $\mathcal{O}=\pi(\Gamma(X))$ and $s$ is given by $(1)$, the projective degree shift.
\end{theorem}

Thus, given a $\kk$-algebra $A$, we denote by $\operatorname{proj}A$ the ample triple $(\operatorname{qgr}A,\pi(A),(1))$.

\begin{remark}
In the commutative case $A=k[x_0,\ldots,x_n]$, we have $\operatorname{qgr}(A)\simeq\operatorname{coh}(\mathbb{P}^n)$ and $\operatorname{QGr}(A)\simeq\operatorname{QCoh}(\mathbb{P}^n)$.
We shall regard $\mathcal{A}$ satisfying assumptions in Theorem~\ref{Thm_AZReconstruction} throughout this paper as the category of coherent sheaves on the noncommutative projective scheme $X$.
\end{remark}

Given an $\mathbb{N}$-graded $\kk$-algebra $A$, there is a section functor $\omega:\operatorname{QGr}(A)\to\operatorname{GrMod}(A)$ of the quotient functor $\pi$ which gives an adjunction (\cite[2.2.2]{AZ94})
\begin{equation*}
\pi:\operatorname{GrMod}(A)\leftrightarrows\operatorname{QGr}(A):\omega,
\end{equation*}
and in particular, for any $\mathcal{F}\in\operatorname{QGr}(A)$, $\pi\omega(\mathcal{F})\cong\mathcal{F}$ (\cite[Proposition 4.3]{P73}).
In fact, this functor $\omega$ is what we give in Definition~\ref{Def_GlobalSecModuleStruct}.
This result is well-known; we give the proof only for completeness.

\begin{lemma}\label{Lemma_SectionFunctor}
Given a graded $\kk$-algebra $A$, there is a natural isomorphism of abelian groups
\begin{equation}\label{Eq_SectionFunctor}
\operatorname{Hom}_{\operatorname{QGr}(A)}(\pi(M),\mathcal{F})\cong\operatorname{Hom}_{\operatorname{GrMod}(A)}(M,\Gamma(\mathcal{F}))_0
\end{equation}
for all $M$ and $\mathcal{F}$, hence $\Gamma$ is the right adjoint of $\pi$ and $\omega=\Gamma$.
\end{lemma}
\begin{proof}
We first construct the canonical map $\operatorname{ev}_{\mathcal{F}}:\pi\Gamma(\mathcal{F})\to\mathcal{F}$.
For any $s\in\operatorname{Hom}_{\operatorname{QGr}(A)}(\mathcal{O},\mathcal{F}(n))$, it gives $s(-n):\mathcal{O}(-n)\to\mathcal{F}$.
Consider the graded free right $A$-module
\begin{equation*}
P:=\bigoplus_{\substack{s\in\Gamma(\mathcal{F})\text{ homogeneous}}}e_s\cdot A(-\deg s),
\end{equation*}
where $e_s$ is a formal generator of degree $\deg s$.
There is a natural graded surjection $q\colon P\longrightarrow\Gamma(\mathcal{F})$, defined by $e_s\longmapsto s$.
Since $\pi(A(-n))=\mathcal{O}(-n)$, all $s(-n)$ assemble to a morphism $\varphi:\pi(P)\longrightarrow\mathcal{F}$.
We claim that $\varphi$ vanishes on $\pi(\operatorname{Ker}q)$.
Indeed, let $r=\sum_i e_{s_i}a_i\in\operatorname{Ker}q$ be homogeneous of degree $d$, where $s_i\in\Gamma(\mathcal{F})_{n_i}$, and $a_i\in A_{d-n_i}$.
Since $r$ is in the kernel, we have $\sum_i s_i a_i=0$ in $\Gamma(\mathcal{F})_d$.
By the definition of the graded $A$-module structure on $\Gamma(\mathcal{F})$, the element $s_i a_i$ is represented by the composite
\begin{equation*}
\mathcal{O}\xrightarrow{a_i}\mathcal{O}(d-n_i)\xrightarrow{s_i(d-n_i)}\mathcal{F}(d).
\end{equation*}
Consequently, $\sum_i s_i a_i=0$, which means precisely that the corresponding morphism $\mathcal{O}\to\mathcal{F}(d)$ is zero.
After shifting by $-d$, the corresponding morphism $\mathcal{O}(-d)\longrightarrow\mathcal{F}$ is zero.
This is exactly the restriction of $\varphi$ to the copy of $A(-d)$ determined by the homogeneous relation $r$.
Hence $\varphi\circ\pi(K\hookrightarrow P)$=0.
Therefore $\varphi$ factors uniquely through $\pi(q)$, giving a morphism $\operatorname{ev}_{\mathcal{F}}:\pi\Gamma(\mathcal{F})\longrightarrow\mathcal{F}$ and the map $\operatorname{Hom}_{\operatorname{GrMod}(A)}(M,\Gamma(\mathcal{F}))_0\to\operatorname{Hom}_{\operatorname{QGr}(A)}(\pi(M),\mathcal{F})$ is given by $f\mapsto\operatorname{ev}_{\mathcal{F}}\circ\pi(f)$.

Then we show Equation~\eqref{Eq_SectionFunctor} holds for $M=A$, namely $\operatorname{Hom}_{\operatorname{QGr}(A)}(\mathcal{O},\mathcal{F})\cong\operatorname{Hom}_{\operatorname{GrMod}(A)}(A,\Gamma(\mathcal{F}))_0$.
This is clear since $\operatorname{Hom}_{\operatorname{GrMod}(A)}(A,\Gamma(\mathcal{F}))_0\cong\Gamma(\mathcal{F})_0$, which is by definition $\operatorname{Hom}_{\operatorname{QGr}(A)}(\mathcal{O},\mathcal{F})$.

For general $M$, there is an exact sequence
\begin{equation*}
P_1\to P_0\to M\to 0
\end{equation*}
where $P_1,P_0$ are free.
Applying the functor $\operatorname{Hom}_{\operatorname{GrMod}(A)}(-,\Gamma(\mathcal{F}))_0$ yields a commutative diagram
\begin{center}
\begin{tikzcd}
0\arrow{r}{}&\operatorname{Hom}_{\operatorname{GrMod}(A)}(M,\Gamma(\mathcal{F}))_0\arrow{r}{}\arrow{d}{}&\operatorname{Hom}_{\operatorname{GrMod}(A)}(P_0,\Gamma(\mathcal{F}))_0\arrow{r}{}\arrow{d}{}&\operatorname{Hom}_{\operatorname{GrMod}(A)}(P_1,\Gamma(\mathcal{F}))_0\arrow{d}{}\\
0\arrow{r}{}&\operatorname{Hom}_{\operatorname{QGr}(A)}(\pi(M),\mathcal{F})\arrow{r}{}&\operatorname{Hom}_{\operatorname{QGr}(A)}(\pi(P_0),\mathcal{F})\arrow{r}{}&\operatorname{Hom}_{\operatorname{QGr}(A)}(\pi(P_1),\mathcal{F}).
\end{tikzcd}
\end{center}
The right two vertical maps are isomorphisms since $\operatorname{Tor}$ is a localizing subcategory.
By five lemma, the map $\operatorname{Hom}_{\operatorname{GrMod}(A)}(M,\Gamma(\mathcal{F}))_0\to\operatorname{Hom}_{\operatorname{QGr}(A)}(\pi(M),\mathcal{F})$ is an isomorphism.
\end{proof}

\begin{definition}[{\cite[Section 3, Section 4, 7.0.1]{AZ94}}]
The cohomology group of $\mathcal{F}\in\mathcal{A}$ associated to the ample triple $X=(\mathcal{A},\mathcal{O},s)$ is
\begin{equation*}
\operatorname{H}^m(X,\mathcal{F}):=\operatorname{Ext}^m(\mathcal{O},\mathcal{F}).
\end{equation*}
We also denote by
\begin{equation*}
\underline{\operatorname{H}}^m(X,\mathcal{F}):=\bigoplus_{n\in\mathbb{Z}}\operatorname{Ext}^m(\mathcal{O},\mathcal{F}(n))
\end{equation*}
and
\begin{equation*}
\underline{\operatorname{Ext}}^m(\mathcal{F},\mathcal{G}):=\bigoplus_{n\in\mathbb{Z}}\operatorname{Ext}^m(\mathcal{F},\mathcal{G}(n))
\end{equation*}
the graded cohomology and graded $\mathrm{Ext}$ groups respectively.
\end{definition}

If $\mathcal{A}$ is given by $\operatorname{QGr}(A)$ for $A$ right Noetherian and connected, then $\mathcal{A}$ has enough injective objects (\cite[Proposition 7.1]{AZ94}), so $\operatorname{Ext}^m_{\mathcal{A}}(-,-)$ is defined for all $m$ and gives long exact sequences in each variable.
If $\mathcal{A}:=\operatorname{qgr}(A)$, $\operatorname{Ext}^m_{\mathcal{A}}(-,-)$ is defined to be $\operatorname{Ext}^m_{\operatorname{QGr}(A)}(-,-)$ as in \cite[\S7]{AZ94}.


\begin{definition}
Given a triple $X:=(\mathcal{A},\mathcal{O},s)$, an object $\mathcal{L}$ in $\mathcal{A}$ is called locally free if $\mathcal{L}\cong\bigoplus_{j=1}^r\mathcal{O}(-b_j)$ where $b_j$ are integers.
For a locally free object $\mathcal{L}$, we define
\begin{equation}\label{Eq_TensorProd}
\mathcal{L}\otimes \mathcal{F}:=\bigoplus_{j=1}^r\mathcal{F}(-b_j).
\end{equation}
\end{definition}

\begin{lemma}\label{Lemma_DualBundle}
Given an ample triple $X=(\mathcal{A},\mathcal{O},s)$.
\begin{enumerate}
\item A locally free object $\mathcal{L}$ in $\mathcal{A}$ has a dual object $\mathcal{L}^\vee$ in the sense that
\begin{equation*}
\operatorname{Hom}(\mathcal{L}\otimes\mathcal{F},\mathcal{G})\cong\operatorname{Hom}(\mathcal{F},\mathcal{L}^\vee\otimes \mathcal{G})
\end{equation*}
natural for all $\mathcal{F},\mathcal{G}$ in $\mathcal{A}$.
\item For any locally free object $\mathcal{L}$, $\underline{\operatorname{Hom}}(\mathcal{L},\mathcal{F})$ is naturally a right $\Gamma(X)$-module.
If furthermore $X=(\mathcal{A},\mathcal{O},s)=(\operatorname{QGr}(A),\pi(A),(1))$, we always regard $\underline{\operatorname{Hom}}(\mathcal{L},\mathcal{F})$ as a right $A$-module.
\item If $X=(\mathcal{A},\mathcal{O},s)$ is given by $(\operatorname{QGr}(A),\pi(A),(1))$ for an $\mathbb{N}$-graded ring $A$, then $\mathcal{H}\mathrm{om}(\mathcal{L},\mathcal{F}):=\pi(\underline{\operatorname{Hom}}(\mathcal{L},\mathcal{F}))$ is an object in $\mathcal{A}$, and
\begin{equation*}
\begin{split}
\operatorname{Hom}(\mathcal{O},\mathcal{H}\mathrm{om}(\mathcal{L},\mathcal{F}))&\cong\operatorname{Hom}(\mathcal{L},\mathcal{F}),\\
\underline{\operatorname{Hom}}(\mathcal{O},\mathcal{H}\mathrm{om}(\mathcal{L},\mathcal{F}))&\cong\underline{\operatorname{Hom}}(\mathcal{L},\mathcal{F}).
\end{split}
\end{equation*}
If furthermore $A$ is right Noetherian and $\mathcal{F}\in\operatorname{qgr}(A)$, then $\mathcal{H}\mathrm{om}(\mathcal{L},\mathcal{F})\in\operatorname{qgr}(A)$.
\end{enumerate}
\end{lemma}
\begin{proof}
\begin{enumerate}
\item Suppose $\mathcal{L}\cong\bigoplus_{j=1}^r\mathcal{O}(-b_j)$, define $\mathcal{L}^\vee:=\bigoplus_{j=1}^r\mathcal{O}(b_j)$.
The statement is clear since $s$ is an autoequivalence.
\item Write $\mathcal{L}\cong\bigoplus_{j=1}^r\mathcal{O}(-b_j)$, then $\underline{\operatorname{Hom}}(\mathcal{L},\mathcal{F})=\bigoplus_{j=1}^r\Gamma(\mathcal{F}(b_j))$, and the conclusion is clear.
\item Write $\mathcal{L}\cong\bigoplus_{j=1}^r\mathcal{O}(-b_j)$, then we have isomorphisms of graded $\Gamma(X)$-modules
\begin{equation*}
\underline{\operatorname{Hom}}(\mathcal{O},\mathcal{H}\mathrm{om}(\mathcal{L},\mathcal{F}))\cong\bigoplus_{j=1}^r\Gamma(\pi\circ\Gamma(\mathcal{F}(b_j)))\cong\bigoplus_{j=1}^r\Gamma(\mathcal{F}(b_j))\cong\underline{\operatorname{Hom}}(\mathcal{L},\mathcal{F}),
\end{equation*}
and taking degree $0$ part yields $\operatorname{Hom}(\mathcal{O},\mathcal{H}\mathrm{om}(\mathcal{L},\mathcal{F}))\cong\operatorname{Hom}(\mathcal{L},\mathcal{F})$.
It can also be easily verified that $\mathcal{L}^\vee\cong\mathcal{H}\mathrm{om}(\mathcal{L},\mathcal{O})$.

The last statement is also clear since $\pi\circ\Gamma=\operatorname{id}$ and $(1)$ is an autoequivalence, both preserving Noetherian objects.
\end{enumerate}
\end{proof}

\begin{definition}\label{Def_Syzygy}
Given an ample triple $X:=(\mathcal{A},\mathcal{O},s)$, a syzygy (locally free resolution) of $\mathcal{F}\in\mathcal{A}$ associated to ample triple $X=(\mathcal{A},\mathcal{O},s)$ is an exact sequence
\begin{equation*}
\cdots\to\mathcal{L}^{-m}\to\cdots\to\mathcal{L}^{-1}\to\mathcal{L}^0\to\mathcal{F}\to0
\end{equation*}
where $\mathcal{L}^{-m}$ is of the form $\mathcal{L}^{-m}\cong\bigoplus_{i=1}^{r_m}\mathcal{O}(-b_{m,i})$.
\end{definition}

The next notion is a categorical generalization to the notion of dimension of a projective variety:

\begin{definition}
Given an ample triple $X:=(\mathcal{A},\mathcal{O},s)$, we say $X$ has cohomological dimension $d$ if
\begin{itemize}
\item[(CD$\phantom{ }_d$)] $\operatorname{H}^m(X,\mathcal{F})=0$ for all $m>d$ and all $\mathcal{F}\in\mathcal{A}$.
\end{itemize}
\end{definition}

Next we give a vanishing result of Serre type.
Unlike the similar result in classical algebraic geometry, it cannot be done by embedding into a projective space, where such a result can be easily established.
See for instance \cite[Lemma 2.1]{S00}.
Here we provide a detailed proof so that the bound could be explicitly computed.

\begin{lemma}\label{Lemma_SerreVanishing}[cf {\cite[Theorem 7.4 (H5)]{AZ94}}]
Fix a positive integer $m$.
Suppose $X=(\mathcal{A},\mathcal{O},s)$ is an ample triple of cohomological dimension $d$.
Suppose $X$ satisfies the following (Serre vanishing) condition:
\begin{itemize}
\item[(SV$_q$)] There is an integer $n_0(q)$ such that for all $n\geq n_0(q)$, $\mathrm{H}^q(X,\mathcal{O}(n))=0$
\end{itemize}
for every positive $q$.
Then for any $\mathcal{F}\in\mathcal{A}$, $\operatorname{H}^m(X,\mathcal{F}(t))=0$ for sufficiently large $t$.
\end{lemma}
\begin{proof}
By (A1), applied repeatedly, choose a syzygy of $\mathcal{F}$ in the sense of Definition~\ref{Def_Syzygy}:
\begin{equation*}
\cdots\to\mathcal{L}_k\to\cdots\to\mathcal{L}_1\to\mathcal{L}_0\to\mathcal{F}\to0,
\end{equation*}
where $\mathcal{L}_k\cong\bigoplus_{i=1}^{r_k}\mathcal{O}(-b_{k,i})$.
We will only need the terms $\mathcal{L}_0,\dots,\mathcal{L}_{d-m}$ of this resolution. Set $\mathcal{K}_0:=\mathcal{F}$ and, for $0\leq k\leq d-m$, let $\mathcal{K}_{k+1}$ be the $k$-th syzygy module of the resolution above, so that
\begin{equation*}
0\to\mathcal{K}_{k+1}\to\mathcal{L}_k\to\mathcal{K}_k\to0
\end{equation*}
is exact for each such $k$.
Set
\begin{equation}\label{Eq_RecursiveBound}
B_k:=\max_{1\le i\le r_k}\{n_0(m+k)+b_{k,i}\},\qquad k=0,\dots,d-m,
\end{equation}
and $N_m(\mathcal{F}):=\max_{0\le k\le d-m}B_k$.
We show by downward induction on $k=d-m,d-m-1,\dots,0$ that
\begin{equation*}
\mathrm{H}^{m+k}(X,\mathcal{K}_k(t))=0\quad\text{for all } t\ge\max_{k\leq l\le d-m}B_{l}.\tag{$*_k$}
\end{equation*}
Since $N_m(\mathcal{F})\geq\max_{k\leq l\leq d-m}B_{l}$ for every $k$, and when $t\geq N_m(\mathcal{F})$, $(*_0)$ is exactly the lemma.

For $k=d-m$, the exact sequence $0\to\mathcal{K}_{d-m+1}\to\mathcal{L}_{d-m}\to\mathcal{K}_{d-m}\to0$ gives
\begin{equation*}
\mathrm{H}^d(\mathcal{L}_{d-m}(t))\longrightarrow\mathrm{H}^d(\mathcal{K}_{d-m}(t))\longrightarrow\mathrm{H}^{d+1}(\mathcal{K}_{d-m+1}(t))
\end{equation*}
which is exact at the middle position.
The right term vanishes for \emph{each} $t\ge0$ due to the cohomological dimension of $X$.
For $t\ge B_{d-m}$, the left term vanishes by (SV$_d$) since $\mathrm{H}^d(\mathcal{L}_{d-m}(t))=\bigoplus_i^{r_{d-m}}\mathrm{H}^d(\mathcal{O}(-b_{d-m,i}+t))$ and $-b_{d-m,i}+t\geq n_0(d)$.
Hence $\mathrm{H}^d(\mathcal{K}_{d-m}(t))=0$ for $t\geq B_{d-m}$, which is $(*_{d-m})$.

Now fix $1\leq k\leq d-m$ and assume $(*_k)$. The exact sequence $0\to\mathcal{K}_k\to\mathcal{L}_{k-1}\to\mathcal{K}_{k-1}\to0$ again gives
\begin{equation*}
\mathrm{H}^{m+k-1}(\mathcal{L}_{k-1}(t))\longrightarrow\mathrm{H}^{m+k-1}(\mathcal{K}_{k-1}(t))\longrightarrow \mathrm{H}^{m+k}(\mathcal{K}_k(t)).
\end{equation*}
For $t\geq B_{k-1}$, the left term vanishes by (SV)$_{m+k-1}$ exactly as above. For $t\geq\max_{k\leq l\leq d-m} B_{l}$, the right term vanishes by $(*_k)$. Hence $\mathrm{H}^{m+k-1}(\mathcal{K}_{k-1}(t))=0$, which is $(*_{k-1})$.
\end{proof}

\begin{corollary}\label{Cor_HigherSurjectivity}
Fix $0\le m\le d$, and suppose $X$ is as in Lemma~\ref{Lemma_SerreVanishing}, satisfying (SV$_j$).
Then for every epimorphism $f:\mathcal{F}\to\mathcal{G}$ in $\mathcal{A}$, the induced map $\mathrm{H}^m(X,\mathcal{F}(t))\to\mathrm{H}^m(X,\mathcal{G}(t))$ is surjective for every $t\ge N_{m+1}(\operatorname{Ker}f)$.
\end{corollary}
\begin{proof}
The short exact sequence $0\to\mathcal{K}\to\mathcal{F}\xrightarrow{f}\mathcal{G}\to0$ gives
\begin{equation*}
\mathrm{H}^m(X,\mathcal{F}(t))\xrightarrow{f_*}\mathrm{H}^m(X,\mathcal{G}(t))\xrightarrow{\delta}
\mathrm{H}^{m+1}(X,\mathcal{K}(t))
\end{equation*}
which is exact at the middle position.
Now $\mathrm{H}^{m+1}(X,\mathcal{K}(t))=0$ for $t\geq N_{m+1}(\mathcal{K})$ by Lemma~\ref{Lemma_SerreVanishing}, and hence $f_*$ is surjective.
\end{proof}

\begin{remark}
Unlike the commutative case where all finite dimensional projective schemes can be embedded into projective spaces, the large number depends on a choice of locally free resolution.
We shall later see in Section~\ref{Sec_MinimalRes} that under certain assumptions, there is a canonical choice.
\end{remark}

\begin{remark}\label{Rem_TorsionExpected}
For $m\geq1$, we can show using Lemma~\ref{Lemma_SerreVanishing} that $\underline{\mathrm{H}}^m(X,\mathcal{F})_{\geq0}$ is torsion as a $\Gamma(X)$-module for all $\mathcal{F}\in\mathcal{A}$, under appropriate assumptions.
However, $\mathbb{R}\Gamma_{\mathfrak{m}}$ is right adjoint to the inclusion of the torsion subcategory
\begin{equation*}
D(\operatorname{Tor})\hookrightarrow D(\operatorname{GrMod}(A))
\end{equation*}
and from this viewpoint, this torsion statement can be derived even without some of the assumptions in Lemma~\ref{Lemma_SerreVanishing}.
\end{remark}

We record the next two lemmas for completeness.
The results are standard homological algebra, presented in slightly different forms in other sources, for instance \cite[pp~76-77]{H06}.

\begin{lemma}\label{Lemma_CanonicalIsoOfDerived}
Fix an integer $n$.
Let $\mathcal{A}$ be an abelian category with enough injectives, and let $\Gamma:\mathcal{A}\to\mathbf{Ab}$ be a left exact additive functor.
Let $C^\bullet$ be a bounded cochain complex in $\mathcal{A}$ and denote by
\begin{equation*}
\eta_C^n:\mathrm{H}^n(\Gamma(C^\bullet))\to\mathrm{H}^n(\mathbb{R}\Gamma(C^\bullet))
\end{equation*}
the natural comparison map.
\begin{enumerate}
\item If $\mathbb{R}^{n-j}\Gamma(C^j)=0$ for every $j<n$, then $\eta_{C}^n$ is surjective and $\eta_{C}^{n+1}$ is injective.
\item If $\mathbb{R}^{n-1-j}\Gamma(C^j)=0$ for every $j<n-1$, then $\eta_{C}^{n-1}$ is surjective and $\eta_{C}^{n}$ is injective.
\end{enumerate}
\end{lemma}
\begin{proof}
For an integer $j$, denote by $C^{\geq j}$ the brutal truncation $(C^{\geq j})^k=\begin{cases}0,&k<j,\\ C^k,&k\geq j\end{cases}$.
There is a degreewise split short exact sequence of complexes $0\to C^{\geq j+1}\to C^{\geq j}\to C^j[-j]\to0$, which induces a commutative diagram of exact cohomology sequences:
\begin{center}
\begin{tikzcd}
\mathrm{H}^n(\Gamma(C^{\geq j+1}))\arrow{r}{\iota_*}\arrow{d}{\eta_{C^{\geq j+1}}^n}&\mathrm{H}^n(\Gamma(C^{\geq j}))\arrow{r}{\pi_*}\arrow{d}{\eta_{C^{\geq j}}^n}&\mathrm{H}^n(\Gamma(C^j[-j]))\arrow{r}{\partial}\arrow{d}{\eta_{C^j[-j]}^n}&
\mathrm{H}^{n+1}(\Gamma(C^{\geq j+1}))\arrow{d}{\eta_{C^{\geq j+1}}^{n+1}}\\
\mathrm{H}^n\mathbb{R}\Gamma(C_{\ge j+1}^{\bullet})\arrow{r}{\iota_*}&\mathrm{H}^n\mathbb{R}\Gamma(C_{\ge j}^{\bullet})\arrow{r}{\pi_*}&\mathrm{H}^n\mathbb{R}\Gamma(C^j[-j])\arrow{r}{\partial}&\mathrm{H}^{n+1}\mathbb{R}\Gamma(C_{\ge j+1}^{\bullet}).
\end{tikzcd}
\end{center}
Since $C^j[-j]$ has only one nonzero term, $\mathrm{H}^q(\Gamma(C^j[-j]))=0$ for all $q\neq j$ and $\mathrm{H}^j(\Gamma(C^j[-j]))=\Gamma(C^j)$, while $\mathrm{H}^q(\mathbb{R}\Gamma(C^j[-j]))=\mathbb{R}^{q-j}\Gamma(C^j)$ when $q\geq j$, and $\mathrm{H}^q(\mathbb{R}\Gamma(C^j[-j]))=0$ when $q<j$.
Consequently, $\eta_{C^j[-j]}^q$ is injective for every $q$ and $\eta_{C^j[-j]}^n$ is surjective if $\mathbb{R}^{n-j}\Gamma(C^j)=0$ when $j<n$.

Now suppose $\mathbb{R}^{n-j}\Gamma(C^j)=0$ when $j<n$.
Assume inductively that $\eta_{C^{\geq j+1}}^n$ is surjective, and $\eta_{C^{\geq j+1}}^{n+1}$ is injective.
Then a diagram chasing argument can show that $\eta_{C^{\geq j}}^n$ is surjective, and $\eta_{C^{\geq j}}^{n+1}$ is injective.
Descending inductively on $j$ proves $\eta_{C}^n$ is surjective, and $\eta_{C}^{n+1}$ is injective.
Replacing $n$ with $n-1$ we know $\eta_{C}^{n-1}$ is surjective and $\eta_{C}^{n}$ is injective when $\mathbb{R}^{n-1-j}\Gamma(C^j)=0$ for every $j<n-1$.
\end{proof}

\begin{lemma}\label{Lemma_ResolveFirstTerm}
Suppose $X=(\mathcal{A},\mathcal{O},s)=(\operatorname{QGr}(A),\pi(A),(1))$ where $A$ is an $\mathbb{N}$-graded ring.
\begin{enumerate}
\item 
If $\mathcal{I}^\bullet$ is a complex bounded below of injective objects, and $\mathcal{L}$ is a locally free object, then $\mathcal{H}\mathrm{om}^\bullet(\mathcal{L},\mathcal{I}^\bullet)$ is also an injective complex bounded below.
\item If $\mathcal{G}^\bullet\to\mathcal{I}^\bullet$ is an injective resolution of a bounded complex $\mathcal{G}^\bullet$, then so is $\mathcal{H}\mathrm{om}^\bullet(\mathcal{L},\mathcal{G}^\bullet)\to\mathcal{H}\mathrm{om}^\bullet(\mathcal{L},\mathcal{I}^\bullet)$ for $\mathcal{L}$ a locally free object.
\item If $\mathcal{L}^\bullet\to\mathcal{F}^\bullet$ is a syzygy of $\mathcal{F}^\bullet$, then
\begin{equation*}
\operatorname{Ext}^m(\mathcal{L}^\bullet,\mathcal{G}^\bullet)=\operatorname{Ext}^m(\mathcal{F}^\bullet,\mathcal{G}^\bullet)
\end{equation*}
for any $\mathcal{G}^\bullet$, where $\mathcal{F}^\bullet,\mathcal{G}^\bullet$ are bounded complexes in $\mathcal{A}$.
\end{enumerate}
\end{lemma}
\begin{proof}
\begin{enumerate}
\item We show that if $\mathcal{I}$ is injective, so is $\mathcal{H}\mathrm{om}(\mathcal{L},\mathcal{I})$ where $\mathcal{L}\cong\bigoplus_{j=1}^{r}\mathcal{O}(-b_{j})$ is locally free.
By definition,
\begin{equation*}
\mathcal{H}\mathrm{om}(\mathcal{L},\mathcal{I})=\pi(\underline{\operatorname{Hom}}(\mathcal{L},\mathcal{I}))=\bigoplus_{j=1}^{r}\pi(\underline{\operatorname{Hom}}(\mathcal{O},\mathcal{I}(b_{j}))).
\end{equation*}
By Lemma~\ref{Lemma_SectionFunctor}, $\pi(\underline{\operatorname{Hom}}(\mathcal{O},\mathcal{I}(b_{j})))=\mathcal{I}(b_{j})$, which is injective since $s=(1)$ is an autoequivalence.
\item Let $\mathcal{K}^\bullet:=\operatorname{Cone}
(\mathcal{G}^\bullet\to\mathcal{I}^\bullet)$, which is acyclic by definition.
We claim that $\mathcal{H}\mathrm{om}^\bullet(\mathcal{L},\mathcal{K}^\bullet)\cong\operatorname{Cone}
(\mathcal{H}\mathrm{om}^\bullet(\mathcal{L},\mathcal{G}^\bullet)\to\mathcal{H}\mathrm{om}^\bullet(\mathcal{L},\mathcal{I}^\bullet))$ is acyclic, which implies the result.
Indeed, the object $\mathcal{L}$ is locally free, so $\mathcal{H}\mathrm{om}(\mathcal{L},-)$ is an exact functor.
It then follows that $\operatorname{H}^q(\mathcal{H}\mathrm{om}(\mathcal{L},\mathcal{K}^\bullet))=0$ for all $q$.
\item Let $\mathcal{G}^\bullet\to\mathcal{I}^\bullet$ be an injective resolution, and let $\mathcal{K}^\bullet:=\operatorname{Cone}(\mathcal{L}^\bullet\to\mathcal{F}^\bullet)$, which is acyclic and bounded above.
We consider the double complex $C^{p,q}:=\operatorname{Hom}(\mathcal{K}^{-p},\mathcal{I}^q)$.
Fix an integer $q$.
Since $\mathcal{I}^q$ is injective, $\operatorname{Hom}(-,\mathcal{I}^q)$ is exact, so $\operatorname{Hom}(\mathcal{K}^\bullet,\mathcal{I}^q)$ is acyclic.
Since $\mathcal{K}^\bullet$ is bounded above, the double complex $C^{\bullet,\bullet}$ is also bounded left and below. 
By the acyclic assembly lemma (\cite[Lemma 2.7.3]{Wei94}), the total complex $\operatorname{Tot}C^{\bullet,\bullet}$ is acyclic.
Since $\operatorname{Tot}C^{\bullet,\bullet}[1]$ is the mapping cone of $\operatorname{Hom}^\bullet(\mathcal{F}^\bullet,\mathcal{I}^\bullet)\to\operatorname{Hom}^\bullet(\mathcal{L}^\bullet,\mathcal{I}^\bullet)$, its acyclicity means this map is a quasi-isomorphism.
Taking $\mathrm{H}^m$ gives $\operatorname{Ext}^m(\mathcal{F}^\bullet,\mathcal{G}^\bullet)\cong\operatorname{Ext}^m(\mathcal{L}^\bullet,\mathcal{G}^\bullet)$.
\end{enumerate}
\end{proof}

We will end this section by the following key proposition.

\begin{proposition}\label{Prop_SheafExtToHom}
Fix a natural number $m$.
Suppose $X=(\mathcal{A},\mathcal{O},s)=(\operatorname{qgr}(A),\pi(A),(1))$ where $A$ is an $\mathbb{N}$-graded ring.
Suppose $X=(\mathcal{A},\mathcal{O},s)$ is an ample triple of cohomological dimension $d$, and satisfies (SV${}_q$) for all positive integer $q$.
Let $\mathcal{F}^\bullet,\mathcal{G}^\bullet$ be bounded complexes in $\mathcal{A}$, such that a locally free bounded above resolution $\mathcal{L}^\bullet\to\mathcal{F}^\bullet$ exists, then for every sufficiently large integer $t$, there exists an isomorphism of $\kk$-vector spaces
\begin{equation*}
\mathrm{H}^m(\mathrm{Hom}(\mathcal{L}^\bullet,\mathcal{G}^\bullet(t)))\cong\mathrm{Ext}^m(\mathcal{F}^\bullet,\mathcal{G}^\bullet(t)).
\end{equation*}
\end{proposition}
\begin{proof}
Choose an injective resolution $\epsilon:G^\bullet\to\mathcal{I}^\bullet$.
There are double complexes of abelian groups ${}^{\mathrm{I}}C^{p,q}=\operatorname{Hom}_{\mathcal{A}}(\mathcal{L}^{-p},\mathcal{G}^q(t))$ and ${}^{\mathrm{II}}C^{p,q}=\operatorname{Hom}_{\mathcal{A}}(\mathcal{L}^{-p},\mathcal{I}^q(t))$, with total complexes $\operatorname{Tot}({}^{\mathrm{I}}C)=\operatorname{Hom}^{\bullet}(\mathcal{L}^\bullet,\mathcal{G}^\bullet(t))$ and $\operatorname{Tot}(^{\mathrm{II}}C)=\operatorname{Hom}_{\mathcal{A}}^{\bullet}(\mathcal{L}^\bullet,\mathcal{I}^\bullet(t))$ and $\mathrm{H}^m(\operatorname{Tot}(^{\mathrm{II}}C))=\operatorname{Ext}^m_{\mathcal{A}}(\mathcal{L}^\bullet,\mathcal{G}^\bullet(t))$, where the last equality is by Lemma~\ref{Lemma_ResolveFirstTerm}.
The resolution $\epsilon$ induces a map of double complexes $\epsilon^{\bullet,\bullet}:{}^{\mathrm{I}}C^{\bullet,\bullet}\to{}^{\mathrm{II}}C^{\bullet,\bullet}$.
There are spectral sequences
\begin{equation*}
{}^{\mathrm{I}}E_1^{p,q}=\mathrm{H}^q(\operatorname{Hom}(\mathcal{L}^{-p},\mathcal{G}^\bullet(t)))\Longrightarrow_p\mathrm{H}^{p+q}(\operatorname{Hom}^{\bullet}(\mathcal{L}^\bullet,\mathcal{G}^\bullet(t)))
\end{equation*}
and
\begin{equation*}
{}^{\mathrm{II}}E_1^{p,q}=\mathrm{H}^q(\operatorname{Hom}_{\mathcal{A}}(\mathcal{L}^{-p},\mathcal{I}^\bullet(t)))\Longrightarrow_p\operatorname{Ext}^{p+q}_{\mathcal{A}}(\mathcal{F}^\bullet,\mathcal{G}^\bullet(t))
\end{equation*}
induced by the double complexes, and the map $\epsilon^{\bullet,\bullet}$ induces a canonical map $\epsilon^{p,q}_1:^{\mathrm{I}}E_1^{p,q}\to^{\mathrm{II}}E_1^{p,q}$.
Notice that this canonical map $\epsilon^{p,q}_1$ is exactly the canonical morphism
\begin{equation*}
\eta^{p,q}:\mathrm{H}^q(\operatorname{Hom}(\mathcal{L}^{-p},\mathcal{G}^\bullet(t)))\to\mathrm{H}^q(\operatorname{Hom}_{\mathcal{A}}(\mathcal{L}^{-p},\mathcal{I}^\bullet(t)))=\mathrm{H}^q(X,\mathcal{H}\mathrm{om}(\mathcal{L}^{-p},\mathcal{G}^\bullet(t))),
\end{equation*}
Now suppose
\begin{equation}\label{Eq_SheafExtToHomBound}
\begin{split}
t&\geq\max_{\substack{1\leq u\leq\min(m-\inf(\mathcal{G}^\bullet)+\sup(\mathcal{L}^\bullet),d),\\ -\sup(\mathcal{L}^\bullet)\leq s\leq m-u-\inf(\mathcal{G}^\bullet)}}\{N_u(\mathcal{G}^{m-u-s}(b_{s,i}))\},\\
t&\geq\max_{\substack{2\leq v\leq\min(m-\inf(\mathcal{G}^\bullet)+\sup(\mathcal{L}^\bullet),d)+1,\\ -\sup(\mathcal{L}^\bullet)\leq s\leq m-v-\inf(\mathcal{G}^\bullet)}}\{N_{v-1}(\mathcal{G}^{m-v-s}(b_{s,i}))\},
\end{split}
\end{equation}
then we know by Lemma~\ref{Lemma_SerreVanishing} that $\mathrm{H}^{m-s-j}(X,\mathcal{H}\mathrm{om}(\mathcal{L}^{-s},\mathcal{G}^j(t)))=0$ for all $j<m-s$ and $\mathrm{H}^{m-s-1-j}(X,\allowbreak\mathcal{H}\mathrm{om}(\mathcal{L}^{-s},\mathcal{G}^j(t)))=0$ for all $j<m-s-1$.
Thus by Lemma~\ref{Lemma_CanonicalIsoOfDerived} (for $C^\bullet=\mathcal{H}\mathrm{om}(\mathcal{L}^{-s},\mathcal{G}^\bullet(t))$, $\Gamma=\operatorname{Hom}(\mathcal{O},-)$, and $n=m-s$),
\begin{equation}\label{Eq_PushingComparison}
\begin{aligned}
{}^{\mathrm I}E_1^{s,m-s-1}
&\longrightarrow{}^{\mathrm{II}}E_1^{s,m-s-1}
&&\text{is surjective},\\
{}^{\mathrm I}E_1^{s,m-s}
&\longrightarrow{}^{\mathrm{II}}E_1^{s,m-s},&&\text{is an isomorphism, and}\\
{}^{\mathrm I}E_1^{s,m-s+1}
&\longrightarrow{}^{\mathrm{II}}E_1^{s,m-s+1}
&&\text{is injective}.
\end{aligned}
\end{equation}
The spectral sequence construction implies that \eqref{Eq_PushingComparison} holds true at all pages $1\leq r\leq\infty$.
Hence our conclusion.
\end{proof}

\begin{remark}
Proposition~\ref{Prop_SheafExtToHom} recovers \cite[Proposition 2.8]{BDLS26} and \cite[Proposition 2.4]{S00}, see Example~\ref{Example_CommSerreVBound}.
However, we use slightly different bound for indices, largely due to writing reasons.
This different presentation does not affect the final result, since for the non-overlapping indices, the modules would be $0$ and do not contribute.
\end{remark}

\section{The computation of \texorpdfstring{$\operatorname{Ext}$}{Ext} groups over noncommutative projective schemes}

Throughout this section, $A$ will be a right Noetherian connected $\mathbb{N}$-graded algebra unless specified otherwise.

\subsection{Local cohomology, condition \texorpdfstring{$\chi$}{chi}, and \texorpdfstring{$\operatorname{Ext}$}{Ext} groups over algebras}

We first recall some basic definitions and properties of local cohomology.
An element $x$ in a graded right $A$-module $M$ is torsion if $xA_{\geq t}=0$ for some $t$.
We denote $\tau(M)$ the torsion submodule. A module $M$ is called torsion if $\tau(M)=M$.
It can be shown that $\tau(M)=\operatorname{colim}_{n\to\infty}\operatorname{Hom}(A/A_{\geq n},M)$, via the map induced by $\operatorname{Hom}(A/A_{\geq n},M)\to M$, $f\mapsto f(1)$.
We write $\Gamma_{\mathfrak{m}}:=\tau$, where $\mathfrak{m}=A_{\geq1}$.

\begin{definition}
Let $A$ be an $\mathbb{N}$-graded $\kk$-algebra, and let $M$ (resp. $C^\bullet$) be a right $A$-module (resp. complex of right $A$-modules).
The local cohomology of $M$ (resp. $C^\bullet$) is defined to be
\begin{equation*}
\mathrm{H}^i_{\mathfrak{m}}(M):=\operatorname{colim}_{n\to\infty}\operatorname{Ext}_A^i(A/A_{\geq n},M)
\end{equation*}
(resp. $\mathrm{H}^i_{\mathfrak{m}}(C^\bullet):=\operatorname{colim}_{n\to\infty}\operatorname{Ext}_A^i(A/A_{\geq n},C^\bullet)$.)
\end{definition}

There is a four-term exact sequence of right $A$-modules (\cite[(3.12.3), Proposition 7.2]{AZ94})
\begin{equation}\label{Eq_LESLocalCohomology}
0\to\mathrm{H}^0_{\mathfrak{m}}(M)\to M\to\Gamma(\pi M)\to\mathrm{H}^1_{\mathfrak{m}}(M)\to0,
\end{equation}
associated to the first two terms of local cohomology.
It is also not difficult to extend the exact sequence~(\ref{Eq_LESLocalCohomology}) to bounded complex $\mathcal{C}^\bullet$.
In order to compare the middle two terms, we need another finiteness assumption:

\begin{definition}[cf.\ {\cite[Definitions 3.2, 3.7]{AZ94}}]\label{Def_ChiOneCirc}
Let $A$ be an $\mathbb{N}$-graded $\kk$-algebra and let $M$ be a right graded $A$-module.

We say $\chi_i^\circ(M)$ holds for $M$ if $\operatorname{Ext}^j_A(A_0,M)$ is bounded for all $j\leq i$, i.e.\ vanishes outside a finite range of internal degrees.
If $\chi_i^\circ(M)$ holds for all finitely generated module $M$, we say that $\chi_i^\circ$ holds for the graded algebra $A$, and if $\chi_i^\circ$ holds for all $i$, we say that $\chi^\circ$ holds for $A$.

We say $\chi_i(M)$ holds for $M$ if for all $d$, $\operatorname{Ext}^j_A(A/A_{\geq n},M)_{\geq d}$ is finitely generated for large integer $n$ for all $j\leq i$.
If $\chi_i(M)$ holds for all finitely generated module $M$, we say that $\chi_i$ holds for the graded algebra $A$, and if $\chi_i$ holds for all $i$, we say that $\chi$ holds for $A$.
\end{definition}

\begin{proposition}[{\cite[ Corollary 3.6(3), Proposition 3.8 (1)]{AZ94}}]\label{Proposition_ChiConditionEquivalence}
Let $A$ be an $\mathbb{N}$-graded $\kk$-algebra and let $M$ be a finitely generated right graded $A$-module.
\begin{enumerate}
\item $\chi_i^\circ(M)$ holds if and only if $\mathrm{H}^j_{\mathfrak{m}}(M)$ is right bounded for all $j\leq i$.

In particular, there is an integer $c_j(M)$ such that $(\mathrm{H}^j_{\mathfrak{m}}(M))_n=0$ for $n\geq c_j(M)$.
\item $\chi_i(M)$ holds if and only if $\chi_i^\circ(M)$ holds, and for every $j\leq i$, every $d$, and every large $n$, $\operatorname{Ext}^j_A(A/A_{\geq n},M)_{\geq d}$ is finitely generated as an $A_0$-module.
\end{enumerate}
\end{proposition}

\begin{remark}
Proposition~\ref{Proposition_ChiConditionEquivalence} implies that $\chi_i$ is stronger than $\chi_i^\circ$.
It is also known that if $A$ is locally finite, $\chi_i$ is equivalent to $\chi_i^\circ$, and if $A$ is commutative, condition $\chi$ is automatically satisfied.
It is also mentioned in \cite{AZ94} that there is no example of right Noetherian graded $\kk$-algebra which satisfies $\chi_i^\circ$ but not $\chi_i$, and it appears to be so to the authors' knowledge.
\end{remark}


\begin{proposition}\label{Prop_RingExtToHom}
Fix a natural number $m$.
Let $A$ be an $\mathbb{N}$-graded connected $\kk$-algebra satisfying $\chi_1^\circ$, and let $C^\bullet,D^\bullet$ be bounded complexes of graded $A$-modules, such that $C^\bullet$ admits a graded free resolution $F^\bullet\to C^\bullet$ bounded above with $F^{-p}\cong\bigoplus_{i=1}^{r_p}A(-b_{p,i})$, and $D^q$ is finitely generated for each $q$.
Let $e$ be an integer satisfying
\begin{equation}\label{Eq_LocalCohomologyBound}
e\geq\max_{-\sup(C^\bullet)\leq s\leq m-\inf(D^\bullet)+1}\{c_0(D^{m-s}(b_{s,i})),c_0(D^{m-s+1}(b_{s,i})),c_1(D^{m-s-1}(b_{s,i})),c_1(D^{m-s}(b_{s,i}))\},
\end{equation}
then there is an isomorphism of graded vector spaces
\begin{equation*}
(\operatorname{Ext}^m_A(C^\bullet,D^\bullet))_{\geq e}\cong\mathrm{H}^m(\underline{\operatorname{Hom}}_X^\bullet(\pi F^\bullet,\pi D^\bullet))_{\geq e}.
\end{equation*}
\end{proposition}
\begin{proof}
Write $X=(\mathcal{A},\mathcal{O},s)=(\operatorname{qgr}(A),\pi(A),(1))$.
There are double complexes of vector spaces ${}^{\mathrm{I}}C^{p,q}=\operatorname{Hom}_A(F^{-p},D^q)$ and ${}^{\mathrm{II}}C^{p,q}=\Gamma(\pi(\operatorname{Hom}_A(F^{-p},D^q)))$, with total complexes $\operatorname{Tot}({}^{\mathrm{I}}C)=\operatorname{Hom}^{\bullet}_A(F^\bullet,D^\bullet)$ and $\operatorname{Tot}(^{\mathrm{II}}C)=\underline{\operatorname{Hom}}_X^\bullet(\pi F^\bullet,\pi D^\bullet)$.
Apply the exact sequence~\eqref{Eq_LESLocalCohomology} to $\operatorname{Hom}_A(F^{-p},D^q)$, then we have an exact sequence
\begin{equation*}
0\to\mathrm{H}^0_{\mathfrak{m}}(\operatorname{Hom}_A(F^{-p},D^q))\to\operatorname{Hom}_A(F^{-p},D^q)\xrightarrow{\xi^{p,q}}\Gamma(\pi(\operatorname{Hom}_A(F^{-p},D^q)))\to\mathrm{H}^1_{\mathfrak{m}}(\operatorname{Hom}_A(F^{-p},D^q))\to0,
\end{equation*}
Equation~\eqref{Eq_LocalCohomologyBound} implies that the canonical morphism $\xi^{p,q}:\operatorname{Hom}_A(F^{-p},D^q)\to\Gamma(\pi(\operatorname{Hom}_A(F^{-p},D^q)))$ satisfies for all elements of degree at least $e$
\begin{equation}\label{Eq_PushingComparisonLocalCohom}
\begin{aligned}
\xi^{p,q}:\operatorname{Hom}_A(F^{-p},D^q)&\to\Gamma(\pi(\operatorname{Hom}_A(F^{-p},D^q)))&&\text{is surjective for }p+q=m-1,\\
\xi^{p,q}:\operatorname{Hom}_A(F^{-p},D^q)&\to\Gamma(\pi(\operatorname{Hom}_A(F^{-p},D^q)))&&\text{is an isomorphism for $p+q=m$, and}\\
\xi^{p,q}:\operatorname{Hom}_A(F^{-p},D^q)&\to\Gamma(\pi(\operatorname{Hom}_A(F^{-p},D^q)))&&\text{is injective for }p+q=m+1.
\end{aligned}
\end{equation}
By viewing ${}^{\mathrm{I}}C^{p,q}$ and ${}^{\mathrm{II}}C^{p,q}$ as the $0$-th pages ${}^{\mathrm{I}}E_0$ and ${}^{\mathrm{II}}E_0$ of spectral sequences, one shows that \eqref{Eq_PushingComparisonLocalCohom} holds true at all pages $0\leq r\leq\infty$, as in Proposition~\ref{Prop_SheafExtToHom}.
Hence the convergence yields our conclusion.
\end{proof}

Now combining Proposition~\ref{Prop_SheafExtToHom} and Proposition~\ref{Prop_RingExtToHom}, we have

\begin{corollary}\label{Cor_RawResult}
Fix a natural number $m$.
Let $A$ be right Noetherian, connected graded $\kk$-algebra, satisfying $\chi_1^\circ$.
Let $X=(\operatorname{qgr}A,\pi A,(1))$ be ample of cohomological dimension $d$, satisfying $(\mathrm{SV}_q)$ for every positive $q$.
Let $C^\bullet,D^\bullet$ be bounded complexes of graded $A$-modules, such that $C^\bullet$ admits a graded free resolution $F^\bullet\to C^\bullet$ bounded above with $F^{-p}\cong\bigoplus_{i=1}^{r_p}A(-b_{p,i})$, and $D^q$ is finitely generated for each $q$.
Assume the following inequalities
\begin{equation}\label{Eq_BoundInequalities}
\begin{split}
e&\geq\max_{\substack{1\leq u\leq\min(m-\inf(D^\bullet)+\sup(F^\bullet),d),\\ -\sup(F^\bullet)\leq s\leq m-u-\inf(D^\bullet)}}\{N_u(\pi D^{m-u-s}(b_{s,i}))\},\\
e&\geq\max_{\substack{2\leq v\leq\min(m-\inf(D^\bullet)+\sup(F^\bullet),d)+1,\\ -\sup(F^\bullet)\leq s\leq m-v-\inf(D^\bullet)}}\{N_{v-1}(\pi D^{m-v-s}(b_{s,i}))\}\\
e&\geq\max_{-\sup(C^\bullet)\leq s\leq m-\inf(D^\bullet)+1}\{c_0(D^{m-s}(b_{s,i})),c_0(D^{m-s+1}(b_{s,i})),c_1(D^{m-s-1}(b_{s,i})),c_1(D^{m-s}(b_{s,i}))\},
\end{split}
\end{equation}
then there is an isomorphism of graded vector spaces
\begin{equation*}
(\operatorname{Ext}^m_A(C^\bullet,D^\bullet))_{\geq e}\cong\bigoplus_{t\geq e}\operatorname{Ext}^m_X(\pi C^\bullet,\pi D^\bullet(t)).
\end{equation*}
\end{corollary}

\subsection{Minimal resolutions and Betti numbers}\label{Sec_MinimalRes}

In this subsection, we assume that $A$ is right Noetherian, finitely generated, and connected.

\begin{definition}[{\cite[Lemma 1.5.2]{BRSSW12}}]
Let $M$ be a right $A$-module.
It has a graded free resolution
\begin{equation*}
\cdots\longrightarrow F^{-2}\longrightarrow F^{-1}\longrightarrow F^0\longrightarrow M\longrightarrow0.
\end{equation*}
We say the resolution is minimal if $\operatorname{im}(F{-i}\to F^{-i+1})\subseteq F^{-i+1}\mathfrak{m}$ for every $i\geq1$, where $\mathfrak{m}=A_{\geq1}$.
Equivalently, after tensoring with $\kk$, all differentials become zero.
\end{definition}

\begin{proposition}[{\cite[p. 24, Lemma 1.5.2]{BRSSW12}}]\label{Prop_MinimalResolution}
Let $A$ be a right Noetherian connected graded algebra and let $M$ be a finitely generated graded right $A$-module\footnote{A finitely generated module is left bounded.}.
Then $M$ admits a minimal graded free resolution
\begin{equation*}
\cdots\longrightarrow F^{-2}\longrightarrow F^{-1}\longrightarrow F^0\longrightarrow M\longrightarrow0,
\end{equation*}
unique up to a graded isomorphism, and each $F^{-i}$ is finitely generated.

If $M$ has finite projective dimension, then the minimal resolution is finite.
\end{proposition}

Proposition~\ref{Prop_MinimalResolution} holds true for bounded complexes as well, by standard homological algebra.
Suppose $F^\bullet\to C^\bullet$ be a minimal free resolution of a bounded complex $C^\bullet$, then we always have $\sup(F^\bullet)=\sup(C^\bullet)$.

\begin{definition}\label{Def_BettiNum}
The numbers $\beta_{i,j}(M):=\dim_\kk\operatorname{Tor}^A_i(M,k)_j$ are the graded Betti numbers of $M$.
Thus for the minimal resolution, $F^{-i}\cong\bigoplus_j A(-j)^{\beta_{i,j}(M)}$.
\end{definition}

We need to introduce some notations.
Given a minimal resolution $F^\bullet\to M$, with the presentation $F^{-i}\cong\bigoplus_{j=1}^{r_i}A(-\beta_{i,j})$, we then define $\overline{a}_i(M):=\max_j\{\beta_{i,j}\}$, and $\underline{a}_i(M):=\min_j\{\beta_{i,j}\}$, with the conventions $\overline{a}_i(M)=-\infty$ and $\underline{a}_i(M)=+\infty$ when $F_i=0$\footnote{Here we follow the notations in \cite{S00}.}.
Namely, $\overline{a}_i(M)$ and $\underline{a}_i(M)$ are respectively the maximal and minimal degrees of a minimal generator of the $i$-th syzygy module of $M$.
With these notations, we can simplify the inequalities.

\begin{lemma}\label{Lemma_SerreVBound}
Let $A$ be an $\mathbb{N}$-graded right noetherian, connected $\kk$-algebra, of cohomological dimension $d$.
Let $M$ be a finitely generated $A$-graded module, then $N_m(\pi(M))$ can be chosen to be $\max_{0\leq k\leq d-m}\{n_0(m+k)+\overline{a}_k(M)\}$.
\end{lemma}
\begin{proof}
Choose the minimal resolution of $M$, then by Equation~\eqref{Eq_RecursiveBound}, following the proof of Lemma~\ref{Lemma_SerreVanishing}
\begin{equation*}
\max_{0\le k\le d-m}\{B_k\}=\max_{0\le k\le d-m}\max_{1\le i\le r_k}\{n_0(m+k)+\beta_{k,i}(M)\}\leq\max_{0\le k\le d-m}\{n_0(m+k)+\overline{a}_k(M)\}.
\end{equation*}
\end{proof}

\begin{example}\label{Example_CommSerreVBound}
Consider $A=k[x_0,\cdots,x_n]$ and $M$ being an $A$-module, then the cohomological dimension $d=n$ and
\begin{equation}\label{Eq_BasicCohomology}
n_0(m)=\begin{cases}
-n&m=n,\\
-\infty&m>0\text{ and }m\neq n.
\end{cases}
\end{equation}
Then by Lemma~\ref{Lemma_SerreVBound}
\begin{equation*}
N_m(\pi(M))=\max_{0\le k\le n-m}\{n_0(m+k)+\overline{a}_k(M)\}=\max\{-\infty,\cdots,-\infty,\overline{a}_{n-m}(M)-n\}=\overline{a}_{n-m}(M)-n.
\end{equation*}
This result recovers \cite[Lemma 2.1]{S00}.
Then inequalities~\eqref{Eq_SheafExtToHomBound} can be easily simplified to be
\begin{equation*}
\begin{split}
t&\geq\max_{\substack{1\leq u\leq\min(m-\inf(D^\bullet)+\sup(C^\bullet),d),\\ -\sup(F^\bullet)\leq s\leq m-u-\inf(D^\bullet)}}\{\overline{a}_{n-u}(D^{m-u-s})-n-\underline{a}_s(C^\bullet)\},\\
t&\geq\max_{\substack{2\leq v\leq\min(m-\inf(D^\bullet)+\sup(C^\bullet),d)+1,\\ -\sup(F^\bullet)\leq s\leq m-v-\inf(D^\bullet)}}\{\overline{a}_{n-v+1}(D^{m-v-s})-n-\underline{a}_s(C^\bullet)\}.
\end{split}
\end{equation*}
where we take $\mathcal{F}^\bullet=\pi(C^\bullet)$ and $\mathcal{G}^\bullet=\pi(D^\bullet)$.
Therefore we also recover \cite[Proposition 2.8]{BDLS26}.
\end{example}

For a finitely presented graded algebra and a finitely presented graded right module, one can compute the successive syzygies and hence a minimal free resolution by noncommutative Gröbner-basis methods; see for instance \cite{LaS17}.
We shall not focus on the actual computation of the Betti numbers, instead, our assumption is that all Betti numbers are easily known.

\subsection{Cohomological dimension, local duality, and Serre Vanishing constant}

In this subsection, we will focus on expressing the necessary constants in terms of Betti numbers, which are generally regarded as computable.

\begin{lemma}
$n_0(q)=c_{q+1}(A)$ for $q\geq1$, provided both numbers exist.
\end{lemma}
\begin{proof}
There is a canonical isomorphism $\underline{\mathrm{H}}^q(\pi M)\cong\mathrm{H}^{q+1}_{\mathfrak{m}}(M)$ for $q\geq1$ (\cite[Proposition 7.2]{AZ94}), so $\mathrm{H}^q(\pi M(t))\cong\mathrm{H}^{q+1}_{\mathfrak{m}}(M)_t$.
Then the results follow.
\end{proof}

For the cohomological dimension, we have

\begin{proposition}
Let $A$ be right Noetherian, connected graded $\kk$-algebra.
\begin{enumerate}
\item The triple $(\operatorname{qgr}A,\pi(A),(1))$ has cohomological dimension no more than the global dimension of $A$ (\cite[Proposition 7.10 (3)]{AZ94}).
\item The global dimension of $A$ is equal to the projective dimension of $\kk\cong A/A_{\geq1}$, which is the length of the minimal resolution of $\kk_A$ (see for instance \cite[Lemme 3.1, Th\'eor\`eme 3.3]{B05}).
\end{enumerate}
\end{proposition}

Therefore it suffices to know the Betti numbers of the trivial module $\kk_A$ to get an upper bound of the cohomological dimension.
Furthermore, we have

\begin{corollary}
Let $A$ be right Noetherian, connected graded $\kk$-algebra.
If the minimal resolution of $\kk_A$ is of finite length, then $\sup\{i\in\mathbb{Z}\mid\mathrm{H}^i_{\mathfrak{m}}(A)\neq0\}<+\infty$.
\end{corollary}
\begin{proof}
By the canonical isomorphism $\underline{\mathrm{H}}^i(\pi M)\cong\mathrm{H}^{i+1}_{\mathfrak{m}}(M)$ for $i\geq1$ (\cite[Proposition 7.2]{AZ94}).
\end{proof}

The following local duality theorem will be essential to link different constants:

\begin{theorem}\label{Thm_LocalDuality}[{\cite[Theorem 2.3]{J99}, \cite[Theorem 5.1]{vdB97}}]
Let $A$ be an $\mathbb{N}$-graded right noetherian, connected $\kk$-algebra.
Suppose an object $C\in D^-(\operatorname{GrMod}(A))$ satisfies $\sup\{i\in\mathbb{Z}\mid\mathrm{H}^i_{\mathfrak{m}}(C)\neq0\}<+\infty$, then there is a natural isomorphism
\begin{equation*}
\mathbb{R}\Gamma_{\mathfrak{m}}(C)^\vee\cong\mathbb{R}\operatorname{Hom}_A(C,\mathbb{R}\Gamma_{\mathfrak{m}}(A)^\vee),
\end{equation*}
where $(-)^\vee:=\operatorname{Hom}_\kk(-,\kk)$.
\end{theorem}

\begin{proposition}\label{Proposition_ChiCircConst}
Let $m$ be a fixed number.
Let $A$ be an $\mathbb{N}$-graded right noetherian, connected $\kk$-algebra satisfying condition $\chi_1^\circ$, and $\operatorname{proj}A$ has cohomological dimension $d$.
Let $M$ be a finitely generated $A$-graded module.
For
\begin{equation*}
e\geq\max_{0\leq k\leq d+1-m}\{\overline{a}_k(M)+c_{m+k}(A)\},
\end{equation*}
we have $(\mathrm{H}_{\mathfrak{m}}^m(M))_{\geq e}=0$.
Namely, $c_m(M)=\max_{0\leq k\leq d+1-m}\{\overline{a}_k(M)+c_{m+k}(A)\}$.
\end{proposition}
\begin{proof}
Let $F^\bullet\to M$ be the minimal resolution of $M$, then $\operatorname{Hom}_A(F^{-p},\mathrm{H}_{\mathfrak{m}}^q(A)^\vee)\cong\bigoplus_{j=1}^{r_{p}}\mathrm{H}_{\mathfrak{m}}^q(A)^\vee(\beta_{p,j})$.
Therefore $\operatorname{Hom}_A(F^{-p},\mathrm{H}_{\mathfrak{m}}^q(A)^\vee)_e=0$ when $e\leq-c_q(A)-\overline{a}_p(M)$, whose subquotient $\operatorname{Ext}_A^p(M,\mathrm{H}_{\mathfrak{m}}^q(A)^\vee)_e$ vanishes under the same assumption.
There is a spectral sequence with $E_2^{p,-q}:=\operatorname{Ext}_A^p(M,\mathrm{H}_{\mathfrak{m}}^q(A)^\vee)$ converging to $\mathrm{H}^{p-q}(\mathbb{R}\operatorname{Hom}_A(M,\mathbb{R}\Gamma_{\mathfrak{m}}(A)^\vee))$, where by Theorem~\ref{Thm_LocalDuality}, is isomorphic to $\mathrm{H}_{\mathfrak{m}}^{q-p}(M)^\vee$.
Notice that $\mathrm{H}_{\mathfrak{m}}^q(A)=0$ for $q<0$ and $q>d+1$, so $\mathrm{H}_{\mathfrak{m}}^m(M)^\vee_e=0$ provided $e\leq-\max_{0\leq k\leq d+1-m}\{\overline{a}_k(M)+c_{m+k}(A)\}$.
Then the desired result follows by taking linear dual.
\end{proof}

\begin{remark}
As in Proposition~\ref{Proposition_ChiConditionEquivalence}, $c_m(M)$ is defined to be a number without nonzero element above this degree bound in $\mathrm{H}_{\mathfrak{m}}^m(M)$.
It need not be the minimal among all such numbers.
In particular, the inequalities in Proposition~\ref{Proposition_ChiCircConst} are generally not strict.
Hence later we treat the AS--Gorenstein case separately and we obtain stronger inequalities in Example~\ref{Example_ASG}. 
\end{remark}

Now all unknown constants are reduced to the Betti numbers and the $\chi_i^\circ$-constants for $A$ (viewed as a right $A$-module).

\begin{lemma}\label{Lemma_SimpleForm}
The inequalities~\eqref{Eq_BoundInequalities} can be rewritten as
\begin{equation*}
\begin{split}
e&\geq\max_{\substack{-1\leq u\leq\min(m-\inf(D^\bullet)+\sup(C^\bullet),d),\\ -\sup(C^\bullet)\leq s\leq m-u-\inf(D^\bullet)}}\{\max_{0\le k\le d-u}\{c_{u+k+1}(A)+\overline{a}_k(D^{m-u-s})\}-\underline{a}_s(C^\bullet)\},\\
e&\geq\max_{\substack{0\leq v\leq\min(m-\inf(D^\bullet)+\sup(C^\bullet),d)+1,\\ -\sup(C^\bullet)\leq s\leq m-v-\inf(D^\bullet)}}\{\max_{0\le k\le d-v+1}\{c_{v+k}(A)+\overline{a}_k(D^{m-v-s})\}-\underline{a}_s(C^\bullet)\}.
\end{split}
\end{equation*}
\end{lemma}
\begin{proof}
For the Serre vanishing constant $N_m(\mathcal{F})$ (see Lemma~\ref{Lemma_SerreVanishing}), $N_m(\mathcal{F}(t))$ can be replaced by $N_m(\mathcal{F})-t$ by definition.
Thus the first inequality in \eqref{Eq_BoundInequalities} comes from
\begin{align*}
&\max_{\substack{1\leq u\leq\min(m-\inf(D^\bullet)+\sup(C^\bullet),d),\\ -\sup(C^\bullet)\leq s\leq m-u-\inf(D^\bullet)}}\{N_u(\mathcal{G}^{m-u-s}(\beta_{s,i}(C^\bullet)))\}\\
=&\max_{\substack{1\leq u\leq\min(m-\inf(D^\bullet)+\sup(C^\bullet),d),\\ -\sup(C^\bullet)\leq s\leq m-u-\inf(D^\bullet)}}\{N_u(\mathcal{G}^{m-u-s})-\beta_{s,i}(C^\bullet)\}\\
\leq&\max_{\substack{1\leq u\leq\min(m-\inf(D^\bullet)+\sup(C^\bullet),d),\\ -\sup(C^\bullet)\leq s\leq m-u-\inf(D^\bullet)}}\{N_u(\mathcal{G}^{m-u-s})-\underline{a}_s(C^\bullet)\}\\
=&\max_{\substack{1\leq u\leq\min(m-\inf(D^\bullet)+\sup(C^\bullet),d),\\ -\sup(C^\bullet)\leq s\leq m-u-\inf(D^\bullet)}}\{\max_{0\le k\le d-u}\{n_0(u+k)+\overline{a}_k(D^{m-u-s})\}-\underline{a}_s(C^\bullet)\}\\
=&\max_{\substack{1\leq u\leq\min(m-\inf(D^\bullet)+\sup(C^\bullet),d),\\ -\sup(C^\bullet)\leq s\leq m-u-\inf(D^\bullet)}}\{\max_{0\le k\le d-u}\{c_{u+k+1}(A)+\overline{a}_k(D^{m-u-s})\}-\underline{a}_s(C^\bullet)\}.
\end{align*}
All other inequalities can be derived in a similar manner, with the observation that the $\chi_i^\circ$-constant $c_i(M(t))$ (see Proposition~\ref{Proposition_ChiConditionEquivalence}) can be replaced by $c_i(M)-t$ by definition.

Notice that the third inequality in~\eqref{Eq_BoundInequalities} is rearranged as $u=-1,0$ or $v=0,1$ (some $0$-terms are not covered but can be omitted.).
\end{proof}

In fact, the unknown constants $c_i(A)$ can be expressed in terms of certain Betti numbers as well:

\begin{proposition}\label{Proposition_LocalCohomologyBound}
Let $A$ be a connected, locally finite, right Noetherian $\mathbb{N}$-graded $\kk$-algebra satisfying condition $\chi^\circ(A_A)$.
Fix a natural number $m$.
If $e\geq1-\underline{a}_0(\operatorname{Ext}_A^m(\kk_A,A)^\vee)$, then $\mathrm{H}_{\mathfrak{m}}^m(A)_{\geq e}=0$.
Consequently, one may choose $c_m(A)=1-\underline{a}_0(\operatorname{Ext}_A^m(\kk,A)^\vee)$.
\end{proposition}
\begin{proof}
Since $A$ is right Noetherian and connected, it is locally finite (see for instance \cite[p.~1593]{SZ97}), hence $\dim_\kk\operatorname{Ext}_A^m(\kk_A,A)_s\leq\sum_{j=1}^{r_m}\dim_\kk A_{s+\beta_{m,j}}<\infty$.
By Definition~\ref{Def_ChiOneCirc}, $\operatorname{Ext}_A^m(\kk,A)$ is bounded.
On the other hand, by condition $\chi_m^\circ(A_A)$, there exist integers $a,b$ such that $\operatorname{Ext}_A^m(\kk,A)_s=0$ unless $a\leq s\leq b$.
Thus $\operatorname{Ext}_A^m(\kk,A)$ is finite dimensional, and so is the right $A$-module $\operatorname{Ext}_A^m(\kk,A)^\vee$.

The right $A$-module $A_{\geq n-1}/A_{\geq n}$ is annihilated by $\mathfrak{m}:=A_{\geq1}$.
Therefore, as graded right $A$-modules, $A_{\geq n-1}/A_{\geq n}\cong(A/A_{\ge1})(-(n-1))^{\dim_\kk A_{n-1}}\cong\kk(-(n-1))^{\dim_\kk A_{n-1}}$.
The short exact sequence of graded right $A$-modules $0\to A_{\geq n-1}/A_{\geq n}\to A/A_{\geq n}\to A/A_{\geq n-1}\to0$ induces a long exact sequence
\begin{equation*}
\operatorname{Ext}_A^m(A/A_{\ge n-1},A)\to\operatorname{Ext}_A^m(A/A_{\ge n},A)\to\operatorname{Ext}_A^m(A_{\geq n-1}/A_{\ge n},A)\to.
\end{equation*}
By linear duality and the definition of Betti numbers, $\operatorname{Ext}_A^m(\kk,A)_{\geq e}=0$.
By the decomposition $\operatorname{Ext}_A^m(A_{\geq n-1}/A_{\geq n},A)\cong\operatorname{Ext}_A^m(\kk,A)(n-1)^{\oplus\dim_{\kk}A_{n-1}}$, which also vanishes in degrees at least $e$.
Induction then gives $\operatorname{Ext}_A^m(A/A_{\geq n},A)_{\geq e}=0$ for all positive integer $n$.
Taking the direct limit $\mathrm{H}_{\mathfrak{m}}^m(A)=\varinjlim_n\operatorname{Ext}_A^m(A/A_{\geq n},A)$,
we obtain $\mathrm{H}_{\mathfrak{m}}^m(A)_{\geq e}=0$.
\end{proof}

\begin{remark}
Throughout this paper, we regard the computation of $\operatorname{Ext}$ groups over a graded ring as computationally accessible.
Indeed, once the relevant terms and differentials of a graded free resolution are known, the computation of each homogeneous component of the $\operatorname{Ext}$ groups reduces to finite-dimensional linear algebra.
The practical efficiency of our algorithms therefore depends largely on the computation of minimal free resolutions.
The practical efficiency of our algorithms depends largely on the computation of minimal free resolutions.
For finitely presented graded right modules over finitely presented graded algebras, La Scala \cite{LaS17} provides a method of computing syzygies up to a prescribed internal degree by reducing the computation to that of commutative syzygies.
For instance, the minimal free resolution of the trivial module over the universal enveloping algebra of the free nilpotent Lie algebra of class $2$ on three generators was computed in one second using \textsc{Singular}, and in $0.1$ seconds using \textsc{Plural} (\cite[\S\S~8,10]{LaS17}).
Although there is no general guarantee of computational efficiency, we emphasize that for each fixed $m$, our algorithms require only finitely many steps of the resolutions, even when the modules have infinite projective dimension.
Moreover, the information concerning $A$ alone can be computed once and used for different pairs of complexes.
\end{remark}

\subsection{Main result and the algorithm}

We now present our main result in this section.
As mentioned in Section~\ref{Sec_Intro}, the key idea is to take the ring-theoretic $\operatorname{Ext}$ of an appropriate truncation.

\begin{theorem}\label{Thm_Main}
Let $A$ be right Noetherian, connected graded $\kk$-algebra, satisfying condition $\chi_1^\circ$, and $X=\operatorname{proj}A$ has cohomological dimension $d$.
Let $C^\bullet,D^\bullet$ be bounded complexes of finitely generated graded $A$-modules.
Assume the following inequality holds:
\begin{equation}\label{Eq_AlgRaw}
\begin{split}
r&\geq\max_{\substack{-1\leq u\leq\min(m-\inf(D^\bullet)+\sup(C^\bullet),d),\\ -\sup(C^\bullet)\leq s\leq m-u-\inf(D^\bullet)}}\{\max_{0\le k\le d-u}\{c_{u+k+1}(A)+\overline{a}_k(D^{m-u-s})\}\},\\
r&\geq\max_{\substack{0\leq v\leq\min(m-\inf(D^\bullet)+\sup(C^\bullet),d)+1,\\ -\sup(C^\bullet)\leq s\leq m-v-\inf(D^\bullet)}}\{\max_{0\le k\le d-v+1}\{c_{v+k}(A)+\overline{a}_k(D^{m-v-s})\}\}.
\end{split}
\end{equation}
Then there is an isomorphism of graded $\kk$-vector spaces
\begin{equation*}
(\operatorname{Ext}^m_A(C^\bullet_{\geq r},D^\bullet))_{\geq0}\cong\bigoplus_{t\geq0}\operatorname{Ext}^m_X(\pi C^\bullet,\pi D^\bullet(t)).
\end{equation*}
In the case when $A$ satisfies $\chi^\circ(A)$, inequalities~\eqref{Eq_AlgRaw} can be written as
\begin{equation}\label{Eq_AlgDC}
\begin{split}
r&\geq\max_{\substack{-1\leq u\leq\min(m-\inf(D^\bullet)+\sup(C^\bullet),d),\\ -\sup(C^\bullet)\leq s\leq m-u-\inf(D^\bullet)}}\{\max_{0\le k\le d-u}\{1-\underline{a}_0(\operatorname{Ext}_A^{u+k+1}(\kk,A)^\vee)+\overline{a}_k(D^{m-u-s})\}\},\\
r&\geq\max_{\substack{0\leq v\leq\min(m-\inf(D^\bullet)+\sup(C^\bullet),d)+1,\\ -\sup(C^\bullet)\leq s\leq m-v-\inf(D^\bullet)}}\{\max_{0\le k\le d-v+1}\{1-\underline{a}_0(\operatorname{Ext}_A^{v+k}(\kk,A)^\vee)+\overline{a}_k(D^{m-v-s})\}\}.
\end{split}
\end{equation}
The case when $\kk$ is of finite projective dimension will be discussed in Remark~\ref{Rmk_Restriction} and Example~\ref{Example_ASG}.
\end{theorem}
\begin{proof}
First, note that taking truncation gives the same object in $\operatorname{qgr}(A)$, i.e. $\pi(M_{\geq r})\cong\pi(M)$ for any $r\geq0$.
This can be shown by the short exact sequence $0\to M_{\geq r}\to M\to M/M_{\geq r}\to0$ and the fact that $M/M_{\geq r}$ is torsion.
It then suffices to show
\begin{equation*}
\begin{split}
0&\geq\max_{\substack{-1\leq u\leq\min(m-\inf(D^\bullet)+\sup(C^\bullet),d),\\ -\sup(C^\bullet)\leq s\leq m-u-\inf(D^\bullet)}}\{\max_{0\le k\le d-u}\{c_{u+k+1}(A)+\overline{a}_k(D^{m-u-s})\}-\underline{a}_s(C^\bullet_{\geq r})\},\\
0&\geq\max_{\substack{0\leq v\leq\min(m-\inf(D^\bullet)+\sup(C^\bullet),d)+1,\\ -\sup(C^\bullet)\leq s\leq m-v-\inf(D^\bullet)}}\{\max_{0\le k\le d-v+1}\{c_{v+k}(A)+\overline{a}_k(D^{m-v-s})\}-\underline{a}_s(C^\bullet_{\geq r})\}
\end{split}
\end{equation*}
by Corollary~\ref{Cor_RawResult} and Lemma~\ref{Lemma_SimpleForm}.

Let $F^\bullet\to C^\bullet_{\geq r}$ be a minimal free resolution, $F^{-i}\cong\bigoplus_jA(-\beta_{i,j})$, then $\beta_{i,j}\geq r$ for every $i,j$, since the differentials in the resolution $F^\bullet$ can be represented by matrices in $A$ (see \cite[Lemma 1.5.5]{BRSSW12}).

The second part is due to Proposition~\ref{Proposition_LocalCohomologyBound}.
\end{proof}

\begin{corollary}
If furthermore $\mathrm{H}^*(C^\bullet)$ is concentrated at $0$ and $\sup(C^\bullet)=\sup(D^\bullet)=0$, then the isomorphism
\begin{equation*}
(\operatorname{Ext}^m_A(C^\bullet_{\geq r},D^\bullet))_{\geq0}\cong\bigoplus_{t\geq0}\operatorname{Ext}^m_X(\pi C^\bullet,\pi D^\bullet(t)).
\end{equation*}
can be implied by the following inequalities
\begin{equation}\label{Eq_AlgRawMod}
\begin{split}
r&\geq\max_{\substack{-1\leq u\leq\min(m-\inf(D^\bullet),d),\\ 0\leq s\leq m-u-\inf(D^\bullet)}}\{\max_{0\le k\le d-u}\{c_{u+k+1}(A)+\overline{a}_k(D^{m-u-s})\}-s\},\\
r&\geq\max_{\substack{0\leq v\leq\min(m-\inf(D^\bullet),d)+1,\\ 0\leq s\leq m-v-\inf(D^\bullet)}}\{\max_{0\le k\le d-v+1}\{c_{v+k}(A)+\overline{a}_k(D^{m-v-s})\}-s\}.
\end{split}
\end{equation}
\end{corollary}
\begin{proof}
In this case, the inequality $b_{i,j}\geq r$ can be replaced by a stronger inequality $\beta_{i,j}\geq r+i$.
Then the statement follows by the same argument in Theorem~\ref{Thm_Main}.
\end{proof}

\begin{lemma}\label{Lemma_Simplification}
Inequalities~\eqref{Eq_AlgRaw} follow from
\begin{equation*}
r\geq\max_{\substack{0\leq i\leq d+1\\
\inf(D^\bullet)\leq j\leq\min(m+1+\sup(C^\bullet),\sup(D^\bullet))}}
\{\overline{a}_i(D^j)\}+\max_{0\le i\leq d+1}\{c_{i}(A)\}
\end{equation*}
and inequalities~\eqref{Eq_AlgDC} follow from
\begin{equation*}
r\geq\max_{\substack{0\leq i\leq d+1\\
\inf(D^\bullet)\leq j\leq\min(m+1+\sup(C^\bullet),\sup(D^\bullet))}}
\{\overline{a}_i(D^j)\}+1-\min_{0\le i\leq d+1}\{\underline{a}_0(\operatorname{Ext}_A^i(\kk,A)^\vee)\}.
\end{equation*}
\end{lemma}

We now have the following algorithm:

\begin{algorithm}[H]
  \caption{\!\!\textbf{.} \texttt{RHom(F,G)} for $A$ satisfying $\chi^\circ(A)$
  }\label{Alg_RHomDC}
  \begin{algorithmic}[1]
    \smallskip
    \Require two bounded complexes of finitely generated graded modules $C$ and $D$ over $A$ such that $\sup(C) = \sup(D) = 0$, representing complexes $\mathcal{F}$ and $\mathcal{G}$ in $\operatorname{qgr}(A)$
             
    \Ensure a complex of $\kk$-vector spaces whose $m^{\text{th}}$ cohomology is $\operatorname{Ext}^m_X(\mathcal{F}, \mathcal{G})$.
    \State $ExtkA :=$ complex whose formal cohomology group is $\operatorname{Ext}_A^i(\kk,A)$
    \State $T := +\infty$
    \ForAll { $0 \le i \le 1+$ cohomological dimension of $\operatorname{proj}A$ }
      \State $d := $ lowest degree of a generator of $\operatorname{Hom}_\kk(\mathrm{H}^i(ExtkA),\kk)$
      \State $T = \min\{T\,,\, d\}$
    \EndFor
    \State $r := -\infty$ 
    \ForAll { $\inf(D) \le j \le 0$ }
      \State $F :=$ minimal free resolution of $D^j$
      \ForAll { $0 \le i \le \text{cohomological dimension}(\operatorname{proj}A)+1$ }
        \State $d := $ highest degree of a generator of $F_i$
        \State $r \,= \max\{r \,, \; d \}$
      \EndFor
    \EndFor
    \State $C' :=$ minimal free resolution of the truncation $C_{\ge r-T+1}$
    \State \Return $\operatorname{Hom}_A(C', D)_0$
  \end{algorithmic}
\end{algorithm}

\begin{remark}\label{Rmk_Restriction}
We insist that Algorithm~\ref{Alg_RHomDC} computes $\operatorname{Ext}$ groups when the projective dimension of $\kk$ is infinite.
\cite[Theorem 3.6]{DW09} shows that if $A$ admits a balanced dualizing complex (a very mild condition), and $\kk_A$ has finite minimal resolution, then $A$ is AS--Gorenstein.
This is a case that we will discuss in the following example, and a new algorithm only using the AS--Gorenstein information will be provided.
Consequently, Algorithm~\ref{Alg_RHomDC} will be applied in the cases when $\kk_A$ does not have a finite minimal resolution, for instance see Example~\ref{Example_Nonnormal}.
\end{remark}

\begin{example}\label{Example_ASG}
Let $A$ be an AS regular graded ring, of dimension $\delta$ and with AS index $l$.
Then there is a unique ring automorphism $\phi$ of $A$ such that the complex $A(\phi,-l)[\delta]\in D(\operatorname{GrMod}(A^e))$ is a balanced dualizing complex over $A$ (\cite[Corollary 17.3.14]{Y20}).
Consequently, we may take
\begin{equation*}
c_{m}(A)=\begin{cases}
-l+1&m=\delta,\\
-\infty&m\neq\delta.
\end{cases}
\end{equation*}
Then by Proposition~\ref{Proposition_ChiCircConst}, $c_i(M)=\overline{a}_{\delta-i}(M)-l+1$.
Substituting these back to inequalities~\eqref{Eq_AlgRaw}, we have
\begin{equation*}
\begin{split}
r&\geq\max_{\substack{-1\leq u\leq\min(m-\inf(D^\bullet)+\sup(C^\bullet),d),\\ -\sup(C^\bullet)\leq s\leq m-u-\inf(D^\bullet)}}
\{\overline{a}_{\delta-u-1}(D^{m-u-s})\}-l+1,\\
r&\geq\max_{\substack{0\leq v\leq\min(m-\inf(D^\bullet)+\sup(C^\bullet),d)+1,\\ -\sup(C^\bullet)\leq s\leq m-v-\inf(D^\bullet)}}
\{\overline{a}_{\delta-v}(D^{m-v-s})\}-l+1.
\end{split}
\end{equation*}
One sufficient condition could be
\begin{equation}\label{Eq_AlgASG}
r\geq\max\{\overline{a}_i(D^j)\,:\,\delta-\min(m-\inf(D^\bullet)+\sup(C^\bullet),d)-1\leq i\leq\delta,\inf(D^\bullet)\leq j\leq i+m-\delta+1+\sup(C^\bullet)\}-l+1.
\end{equation}
Similarly, inequalities~\eqref{Eq_AlgRawMod} can be written into
\begin{equation*}
\begin{split}
r&\geq\max_{\substack{-1\leq u\leq\min(m-\inf(D^\bullet),d),\\ 0\leq s\leq m-u-\inf(D^\bullet)}}
\{\overline{a}_{\delta-u-1}(D^{m-u-s})-s\}-l+1\\
r&\geq\max_{\substack{0\leq v\leq\min(m-\inf(D^\bullet),d)+1,\\ 0\leq s\leq m-v-\inf(D^\bullet)}}
\{\overline{a}_{\delta-v}(D^{m-v-s})-s\}-l+1
\end{split}
\end{equation*}
and a sufficient condition could be
\begin{equation}\label{Eq_AlgASGMod}
r\geq\max\{\overline{a}_i(D^j)-i\,:\,\delta-\min(m-\inf(D^\bullet),d)-1\leq i\leq\delta,\inf(D^\bullet)\leq j\leq i+m-\delta+1\}+\delta-m-l+1
\end{equation}
under the assumption that $\mathrm{H}^*(C^\bullet)$ is concentrated at $0$ and $\sup(C^\bullet)=\sup(D^\bullet)=0$.

In particular, when $A=S:=\kk[x_0,\cdots,x_n]$ is the polynomial ring with standard grading, the balanced dualizing complex is $A(-n-1)[n+1]$ (\cite[Example 17.3.16]{Y20}).
In this case, essentially inequality~\eqref{Eq_AlgASG} recovers the main result in \cite{BDLS26} and inequality~\eqref{Eq_AlgASGMod} recovers the main result in \cite{S00}.
\end{example}

\begin{algorithm}[H]
  \caption{\!\!\textbf{.} \texttt{RHom(F,G)} for AS--Gorenstein algebra $A$ 
  }\label{Alg_RHomASG}
  \begin{algorithmic}[1]
    \smallskip
    \Require two bounded complexes of finitely generated graded modules $C$ and $D$ over $A$ such that $\sup(C) = \sup(D) = 0$, representing complexes $\mathcal{F}$ and $\mathcal{G}$ of coherent sheaves on $X=(\operatorname{qgr}(A),\pi(A),(1))$.
             
    \Ensure  a complex of $\kk$-vector spaces whose $m^{\text{th}}$ cohomology is $\operatorname{Ext}^m_X(\mathcal{F}, \mathcal{G})$.
    \State $MF :=$ minimal free resolution of $\kk$
    \If{$\operatorname{length}(MF) = +\infty$}
      \State \textbf{Exit}: The minimal resolution of $\kk$ is infinite.
    \EndIf
    \State $n := \text{length}(MF)$
    \State $l :=$ lowest degree of $MF_{n}$
    \State $r := -\infty$
    \ForAll { $\inf(D) \le j \le 0$ }
      \State $F :=$ minimal free resolution of $D^j$
      \ForAll { $0 \le i \le \text{length}(F)$ }
        \State $d := $ highest degree of a generator of $F_i$
        \State $r \,= \max\{r \,, \; d - l + 1 \}$
      \EndFor
    \EndFor
    \State $C' :=$ minimal free resolution of the truncation $C_{\ge r}$
    \State \Return $\operatorname{Hom}_A(C', D)_0$
  \end{algorithmic}
\end{algorithm}

\begin{remark}
The algorithms presented in this section do not check the assumptions.
For instance, to obtain correct computational results using Algorithm~\ref{Alg_RHomASG}, one needs to check the AS--Gorenstein property \textit{a priori}.
Otherwise one may not get the correct computations.
\end{remark}

\section{Examples}\label{Sec_Ex}

To illustrate the applicability of our algorithms, we provide several immediate applications to noncommutative projective geometry.

\begin{example}[Point modules on a quantum projective plane]\label{Example_QuantumPlanePointModules}
Let $q\in\mathbb{C}^\times$ with $q\neq1$, and let
\begin{equation*}
A_q=\mathbb{C}\langle X,Y,Z\rangle/(XY-qYX,\ XZ-ZX,\ YZ-ZY).
\end{equation*}
This is a Noetherian Koszul AS-regular algebra of global dimension $3$ and AS index $3$ (for instance \cite[Theorem 1.2 (3), (5), and (8)]{G12}).
It is the coordinate ring of the noncommutative projective plane.
We focus on the explicit one-parameter family of point modules supported on the line $Z=0$.
For further discussion of the point-module geometry of quantum polynomial algebras, see \cite{BDL16}.

For $a\in\mathbb{C}$, let $P_a$ be the graded right $A_q$-module with basis $e_0,e_1,\ldots$ and action $e_mX=e_{m+1}$, $e_mY=aq^m e_{m+1}$, and $e_mZ=0$.
Equivalently, $P_a=A_q/((Y-aX)A_q+ZA_q)$.
Its minimal free resolution is
\begin{equation*}
0\longrightarrow A_q(-2)\xrightarrow{\left(\begin{smallmatrix}Z\\-(Y-aX)\end{smallmatrix}\right)}A_q(-1)^2\xrightarrow{(Y-aX,Z)}A_q\longrightarrow P_a\longrightarrow0.
\end{equation*}
The composition vanishes because $Z$ is central. Exactness follows by reducing modulo $Z$ and using that $A_q/(Z)$ is a domain, together with the regularity of $Z$.

We apply Algorithm~\ref{Alg_RHomASG} to compute $\operatorname{Ext}^*_{X_q}(\pi P_a,\pi P_b(t))$ for $t\geq0$.
The largest generator degree in the resolution of $P_b(t)$ is $2-t$, giving the cutoff
\begin{equation*}
r=(2-t)-3+1=-t.
\end{equation*}
Since $P_a$ is concentrated in nonnegative internal degrees, $(P_a)_{\geq r}=P_a$ for $t\geq0$.

Thus it suffices to compute $\operatorname{Hom}_{A_q}^\bullet(F_\bullet(P_a),P_b(t))_0$.
Identifying its terms with $\mathbb{C},\mathbb{C}^2,\mathbb{C}$, the differentials are $\delta^0(\lambda)=((bq^t-a)\lambda,0)$, $\delta^1(u,v)=-(bq^{t+1}-a)v$ respectively.
Write $\epsilon_0:=\mathbf{1}_{\{a=q^t b\}}$ and $\epsilon_2:=\mathbf{1}_{\{a=q^{t+1}b\}}$, then $\operatorname{rank}\delta^0=1-\epsilon_0,\operatorname{rank}\delta^1=1-\epsilon_2$.
Consequently,
\begin{equation*}
(\dim\operatorname{Ext}^0,
\dim\operatorname{Ext}^1,
\dim\operatorname{Ext}^2)=(\epsilon_0,\epsilon_0+\epsilon_2,\epsilon_2).
\end{equation*}
All higher Ext groups vanish because the chosen resolution of $P_a$ has length $2$.
In particular,
\begin{align*}
\operatorname{Hom}_{X_q}(\pi P_a,\pi P_b(t))\ne0&\iff a=q^t b,\\
\operatorname{Ext}^2_{X_q}(\pi P_a,\pi P_b(t))\ne0&\iff a=q^{t+1}b.
\end{align*}
Thus the support of $\operatorname{Ext}^1$ is the union of these two loci.
When $q\ne1$, they intersect precisely at $a=b=0$.
At this intersection the dimensions are $(1,2,1)$, whereas away from the intersection each nonzero group has dimension one.
\end{example}

\begin{example}[A nonnormal quotient with a balanced dualizing complex]\label{Example_Nonnormal}
Let $\kk=\mathbb{C}$, and consider the four-variable skew-polynomial ring
\begin{equation*}
S=\kk_{-1}[x,y,z,w]=\frac{\kk\langle x,y,z,w\rangle}{xy+yx,xz+zx,xw+wx,yz+zy,yw+wy,zw+wz}.
\end{equation*}
Then $S$ is a Noetherian connected graded AS-regular algebra.

Let $B=S/(xy,xz)$.
Since the generators anticommute in $S$, the relations in $B$ include $xy=yx=xz=zx=0$, while the remaining pairs of distinct generators anticommute.
A PBW basis of $B$ (in the sense of \cite[\S~5.1]{P70}) is $\{w^d z^c y^b:b,c,d\geq 0\}\bigcup\{w^d x^a:a\geq 1,\ d\geq 0\}$ with respect to the monomial order $w<z<y<x$.
Consequently, the Hilbert series is $H_B(t)=\frac{1}{(1-t)^3}+\frac{1}{(1-t)^2}-\frac{1}{1-t}$, and $\operatorname{GKdim}B=3$.

Consider the quotient algebras $R=B/(x)\cong\kk_{-1}[y,z,w]$, $T=B/(y,z)\cong\kk_{-1}[x,w]$, and $D=B/(x,y,z)\cong\kk[w]$.
The natural maps $R\to D$ and $T\to D$ give a fiber product description $B\cong R\times_D T$ in the category $\operatorname{GrAlg}(\kk)$.
Thus $B$ is an algebraic model of gluing a quantum projective plane and a quantum projective line along a point.

It is useful to observe that $B$ is \emph{not} AS--Gorenstein.
Consider the exact sequence of graded $B$-modules
\begin{equation*}
0\to B\xrightarrow{f}R\oplus T\xrightarrow{g}D\to0,
\end{equation*}
where the map $g$ is the difference of the quotient maps.
The quantum polynomial rings $R$, $T$, and $D$ have local cohomology concentrated in degrees $3$, $2$, and $1$, respectively.
In particular, $\mathrm{H}^1_{\mathfrak{m}}(R\oplus T)=0$, $\mathrm{H}^1_{\mathfrak{m}}(D)\ne0$, where $\mathfrak{m}=B_{\geq1}$.
The associated long exact sequence in local cohomology therefore gives $H^1_{\mathfrak{m}}(D)\hookrightarrow H^2_{\mathfrak{m}}(B)$, so $H^2_{\mathfrak{m}}(B)\ne0$.
Since $\operatorname{GKdim}B=3$, the algebra $B$ is not AS--Gorenstein.

We now verify that Algorithm~\ref{Alg_RHomDC} can be applied:
\begin{enumerate}
\item The central subalgebra $C=\kk[x^2,y^2,z^2,w^2]/(x^2y^2,x^2z^2)\subseteq B$ has the property that $B$ is a finite $C$-module, generated by $\{w^\epsilon z^\delta y^\eta:\epsilon,\delta,\eta\in\{0,1\}\}\bigcup\{x,wx\}$.
It follows that $B$ is Noetherian and PI.
By \cite[Theorem~5.13]{YZ99}, $B$ has a balanced dualizing complex, so $B$ satisfies condition $\chi$ and $\chi^\circ$.
\item The central algebra $C$ has Krull dimension $3$, so $\operatorname{proj}C$ has dimension $2$.
Thus the cohomological dimension of $\operatorname{proj}B$ is $2$ since $B$ is a finite algebra over $C$.
\item The PBW basis implies that $B$ is Koszul (\cite[Theorem~5.3]{P70}) and so its minimal resolution of $\kk_B$ is linear and so $a_i^B(k)=i$.
\end{enumerate}
It is then straightforward to find that $\operatorname{Ext}_B^0(\kk,B)=0,\operatorname{Ext}_B^1(\kk,B)=0,\operatorname{Ext}_B^2(\kk,B)\cong\kk(1),$ and $\operatorname{Ext}_B^3(\kk,B)\cong\kk(2)^2$ using the Koszul resolution.

For $a\in\kk$, define the graded right $B$-module $P_a=B/(xB+zB+(w-ay)B)$.
It has basis $e_0,e_1,\ldots$, with action $e_ny=e_{n+1}$, $e_nw=(-1)^n a e_{n+1}$, and $e_nx=e_nz=0$.
In particular, $P_0=P_y$.
We compute $\operatorname{Ext}^i_{X_B}(\pi P_a,\pi P_b(t))$ for arbitrary $a,b\in\kk$ and $t\in\mathbb{Z}$.

The algebra $B$ has a quadratic Gr\"obner basis and is Koszul.
The first two terms of the minimal graded free resolution of $P_a$ are $F_0=B$, $F_1=B(-1)^3$ and $d_1:F_1\to F_0$ by $e_x\mapsto x$, $e_z\mapsto z$ and $e_l\mapsto w-ay$.
Let $E$ be the vector space $\operatorname{span}_\kk\{w^rx^s:r\geq0,s\geq1\}$, then we have a decomposition of vector spaces $B=R\oplus E$.
With this decomposition, one can show that $\ker d_1$ is generated by $5$ elements $e_xy,e_xz,e_zx,e_xw+e_lx$, and $e_zw+e_lz-ae_zy$.
Thus $F_2\cong B(-2)^5$ with generators $h_1,\ldots,h_5$.
A similar calculation shows that $\ker d_2$ is generated by the following eight degree-three syzygies $h_1x,h_2x,h_1z+h_2y,h_1w+h_4y,h_2w+h_4z,h_3y,h_3z$, and $h_3w+h_5x$ and so $F_3\cong B(-3)^8$.

Since the cohomological dimension of $\operatorname{proj}B$ is $2$, the cutoff in Algorithm~\ref{Alg_RHomDC} is
\begin{equation*}
r=\max_{0\leq i\leq3}\{\overline{a}_i(P_b(t))\}-\min_{0\leq i\leq3}\{\underline{a}_0(\operatorname{Ext}_B^i(\kk,B)^\vee)\}+1=3-t.
\end{equation*}
If $t\geq3$, then $(P_a)_{\geq r}=P_a$, so it suffices to find the cohomology of the complex $\operatorname{Hom}_B(F_\bullet(P_a),P_b(t))_0$.
For $t<3$, the isomorphism $(P_a)_{\geq n}\cong P_{(-1)^n a}(-n)$ helps reduce the computation to the cohomology for $t\geq3$.

Now we assume $t\geq3$.
Using the basis of $P_b$, $\operatorname{Hom}_B(B,P_b(t))_0\cong(P_b(t))_0=(P_b)_t$, so the complex for the computation is
\begin{equation*}
\kk\xrightarrow{\delta^0}\kk^3\xrightarrow{\delta^1}\kk^5\xrightarrow{\delta^2}\kk^8.
\end{equation*}
By definition, the first differential is $\delta^0(c)=(0,0,((-1)^tb-a)c)$, and hence $\operatorname{rank}\delta^0=
\begin{cases}0,&a=(-1)^tb,\\ 1,&a\ne(-1)^tb.\end{cases}$
Similarly, for $(u_1,u_2,u_3)\in\kk^3$, the second differential is $\delta^1(u_1,u_2,u_3)=(u_1,0,0,-(-1)^tbu_1,-(a+(-1)^tb)u_2)$ and $\operatorname{rank}\delta^1=1+\mathbf{1}_{\{a\ne-(-1)^tb\}}$.
And for $(v_1,v_2,v_3,v_4,v_5)\in\kk^5$, the third differential is $\delta^2(v_1,v_2,v_3,v_4,v_5)=(0,0,v_2,(-1)^tbv_1+v_4,(-1)^tb v_2,v_3,0,(-1)^tbv_3)$, so $\operatorname{rank}\delta^2=3$.
Taking cohomology we obtain
\begin{align*}
\dim\operatorname{Ext}^0_{X_B}(\pi P_a,\pi P_b(t))
&=\mathbf{1}_{\{a=(-1)^tb\}},\\
\dim\operatorname{Ext}^1_{X_B}(\pi P_a,\pi P_b(t))
&=\mathbf{1}_{\{a=(-1)^tb\}}+\mathbf{1}_{\{a=-(-1)^tb\}},\\
\dim\operatorname{Ext}^2_{X_B}(\pi P_a,\pi P_b(t))
&=\mathbf{1}_{\{a=-(-1)^tb\}},
\end{align*}
and $\operatorname{Ext}^i_{X_B}(\pi P_a,\pi P_b(t))=0$ for $i\geq3$ by the support of $P_a$ and $P_b$.
In particular, these Ext groups vanish in all degrees whenever $a^2\ne b^2$.
\end{example}

\begin{example}[Cohomology of a quantum hypersurface]\label{Example_Hypersurface}
Let $S=\kk_q[x_0,\ldots,x_n]$ satisfying $x_ix_j=q_{ij}x_jx_i$ be a quantum polynomial ring, where $q_{ij}\in k^\times$, $q_{ii}=1$, and $q_{ij}q_{ji}=1$.
Let $f\in S_e$ be a homogeneous normal regular element of degree $e\geq1$, set $A=S/(f)$, and write $X_A=\operatorname{proj}A$ and $X_S=\operatorname{proj}S$.
We compute the Euler characteristic $\chi(\mathcal{O}_A(v))=\sum_{m\geq0}(-1)^m\dim_\kk\mathrm{H}^m(X_A,\mathcal{O}_A(v))$ using Algorithm~\ref{Alg_RHomASG}.

Let $i:X_A\hookrightarrow X_S$ be the closed immersion induced by $S\twoheadrightarrow A$.
The pushforward $i_*:\operatorname{qgr}(A)\to\operatorname{qgr}(S)$ gives a derived adjunction
\begin{equation*}
\mathbf{R}\operatorname{Hom}_{X_S}(\mathcal{O}_S,i_*\mathcal{O}_A(v))\simeq\mathbf{R}\operatorname{Hom}_{X_A}(\mathbf{L} i^*\mathcal{O}_S,\mathcal{O}_A(v))\simeq\mathbf{R}\operatorname{Hom}_{X_A}(\mathcal{O}_A,\mathcal{O}_A(v)).
\end{equation*}
Thus the cohomology of the complex computed by the algorithm over $S$ computes the desired cohomology on $X_A$.

As an $S$-module, $A(v)$ has minimal free resolution
\begin{equation*}
0\to S(v-e)\xrightarrow{s\mapsto fs}S(v)\to A(v)\to0.
\end{equation*}
Then the cutoff prescribed by the algorithm is $r=\max\{(e-v)-l+1,-v-l+1\}=\max\{e-v-n,-v-n\}=e-v-n$.

Suppose first that $r>0$.
The module $S_{\geq r}$ is a noncommutative analogue of the stable ideal in the sense of \cite{EK90}\footnote{In fact, the ideal $S_{\geq r}$ should be called strongly stable, which is also known as being Borel fixed in the commutative case}.
Thus the minimal free resolution of $S_{\geq r}$ has the form $F_i=S(-r-i)^{\beta_i(r)}$, $0\leq i\leq n$, where $\beta_i(r)=\binom{r+i-1}{i}\binom{r+n}{n-i},0\leq i\leq n$.
A complete argument goes as follows: Denote by $R$ the polynomial ring $\kk[x_0,\cdots,x_n]$.
Define
\begin{equation*}
c(\alpha,\beta):=\prod_{0\le i<j\le n}q_{ij}^{-\alpha_j\beta_i}
\end{equation*}
for $\alpha,\beta\in\mathbb{Z}^{n+1}$.
Then a particular family of maps $\tau_\alpha(x^\beta)=c(\alpha,\beta)x^\beta$ gives $S$ as a twisted algebra of $R$ in the sense of \cite{Z96}, namely, $x*_\tau y=x\tau_\alpha(y)$ for $x\in R_\alpha$.
In particular, for $i<j$, $\tau_{\varepsilon_i}(x_j)=\left(\prod_{k>j}q_{jk}^{-(\varepsilon_i)_k}\right)x_j=x_j$ and $\tau_{\varepsilon_j}(x_i)=q_{ij}^{-1}x_i$, hence $x_j*_\tau x_i=q_{ij}^{-1}x_ix_j$, which is exactly the defining relation.
The same construction applies to right ideals as well, and the twist takes a homogeneous free right $R$-module to a free right $S$-module.
It preserves exactness and minimality: the underlying differentials are unchanged as $\kk$-linear maps, and their homogeneous entries are only rescaled by nonzero scalars.
Therefore the minimal resolution of $R_{\geq r}$ transfers to the minimal right $S$-free resolution of $S_{\geq r}$, preserving every multidegree and every rank.

Now it suffices to find the cohomology of the finite cochain complex $K_v^\bullet=\operatorname{Hom}_S(F_\bullet,A(v))_0$.
Since $\operatorname{Hom}_S(S(-r-i),A(v))_0\cong A_{r+i+v}$ and $r=e-v-n$, its terms are $K_v^i\cong A_{e-n+i}^{\,\beta_i(r)}$, $0\leq i\leq n$, which is finite-dimensional.
Then it suffices to compute the Euler characteristic of this cochain complex of finite-dimensional vector spaces.

The exact sequence $0\to S(-e)\xrightarrow{\cdot f}S\to A\to0$ gives, for $0\leq i\leq n$, $\dim_\kk A_{e-n+i}=\dim_\kk S_{e-n+i}-\dim_\kk S_{i-n}=\binom{e+i}{n}-\binom{i}{n},$ where $S_d=0$ for $d<0$ and $\dim_k S_d=\binom{d+n}{n}$ for $d\geq0$\footnote{We use the convention that $\binom{i}{n}=\frac{i(i-1)\cdots(i-n+1)}{n!}$ when $i<n$.}.
Therefore $\chi(\mathcal{O}_A(v))=\sum_{i=0}^n(-1)^i\dim_k K_v^i=\sum_{i=0}^n(-1)^i\beta_i(r)\left[\binom{e+i}{n}-\binom{i}{n}\right]$.
The binomial identities for the Betti numbers of $S_{\geq r}$ give $\sum_{i=0}^n(-1)^i\beta_i(r)\binom{e+i}{n}=\binom{e-r}{n}$ and $\sum_{i=0}^n(-1)^i\beta_i(r)\binom{i}{n}=\binom{-r}{n}$.
It follows that
\begin{equation*}
\chi(\mathcal{O}_A(v))=\binom{e-r}{n}-\binom{-r}{n}=\binom{v+n}{n}-\binom{v-e+n}{n}.
\end{equation*}

For $r\leq0$, we have $S_{\geq r}=S$ and $F_0=S$, $F_i=0$ for $i>0$; equivalently, $\beta_0(0)=1$ and $\beta_i(0)=0$ for $i>0$.
It then suffices to find the dimension of the vector space $K_v^0=\operatorname{Hom}_S(S,A(v))_0\cong A_v$.
Thus $\chi(\mathcal{O}_A(v))=\dim_k A_v=\binom{v+n}{n}-\binom{v-e+n}{n}$ in this case as well.

For a plane cubic, take $n=2$ and $e=3$.
Then $\chi(\mathcal{O}_A(v))=\binom{v+2}{2}-\binom{v-1}{2}=3v$.
This is a Riemann-Roch type formula over $X_A$ for the sheaf represented by the right module $A(v)$.
\end{example}

\begin{example}\label{Example_SklyaninAlg}
Let $A=A(E,-\tau)$ be a non-degenerate four-dimensional Sklyanin algebra over $\kk=\mathbb{C}$, with associated smooth elliptic quartic $E\subset\mathbb{P}(A_1^*)$ and translation automorphism $p\mapsto p-\tau$ on $E$.
Its point scheme is $E\cup\Sigma,\Sigma=\{e_0,e_1,e_2,e_3\}$, where $e_0,e_1,e_2,e_3$ are the four additional points.
The algebra is Koszul AS-regular of global dimension $4$ and has Hilbert series $H_A(t)=(1-t)^{-4}$; see \cite[Introduction, pp.~36--37]{LS93}.
We denote $X:=\operatorname{proj}A$.

For $s\in E\cup\Sigma$, let $U_s=\{a\in A_1:a(s)=0\}\subseteq A_1$ be the three-dimensional space of linear forms vanishing at $s$.
The corresponding \emph{right}\footnote{
Our fundamental convention is the opposite to \cite{LS93}, with the identification $A(E,\tau)^{\mathrm{op}}\cong A(E,-\tau)$, for us it suffices to remember the sign before the translation $\tau$.
} point module is $P_R(s)=A/(U_sA)$, and we denote $P_R^H(s)=\pi(P_R(s))$.
For $p,q\in E$, let $\ell_{p,q}$ denote the secant (or tangent, if $p=q$) line through $p$ and $q$.
Choose linearly independent $u,v\in A_1$ with $\ell_{p,q}=V(u,v):=\{s\in\mathbb{P}(A_1^*):u(s)=v(s)=0\}$.
The corresponding \emph{right} line module is $L_R(p,q)=A/(uA+vA)$, and $L_R^H(p,q)=\pi L_R(p,q)$.
Let $\sigma$ be the automorphism of the point scheme given by $\sigma(s)=\begin{cases}s-\tau,&s\in E,\\ s,&s\in\Sigma=\{e_0,e_1,e_2,e_3\}
\end{cases}$ (\cite[p.~40]{LS93}).

First, fix $p,q\in E$ and $s\in E$, and we compute $\operatorname{Ext}^*_X(L_R^H(p,q),P_R^H(s))$.
The point module has minimal free resolution
\begin{equation}
0\to A(-3)\to A(-2)^3\xrightarrow{\partial_2}A(-1)^3\xrightarrow{\partial_1}A\to P_R(s)\longrightarrow0,
\end{equation}
see \cite[Proposition~2.13]{LS93}.
Hence the cutoff for Algorithm~\ref{Alg_RHomASG} is $r=\max\{\overline{a}_i(P_R(s))\}-l+1=0$.
The minimal resolution for $(L_R(p,q))_{\geq0}=L_R(p,q)$ is
\begin{equation}\label{Eq_SklyaninLineRes}
0\to A(-2)\xrightarrow{\begin{pmatrix}-b\\ a\end{pmatrix}\cdot}A(-1)^2\xrightarrow{\begin{pmatrix}u&v\end{pmatrix}\cdot}A\to L_R(p,q)\longrightarrow0,
\end{equation}
where $va-ub=0$, see \cite[Corollary~2.9 (a)]{LS93}.
Define the syzygy line $\ell^\sharp:=V(a,b)$.

Applying the functor $\operatorname{Hom}_A(-,P_R(s))_0$ we have a cochain complex
\begin{equation*}
0\to\kk\xrightarrow{\delta^0}\kk^2\xrightarrow{\delta^1}\kk\to0,
\end{equation*}
where $\delta^0(\lambda)=\begin{pmatrix}\lambda u(s)\\ \lambda v(s)\end{pmatrix}$, and $\delta^1(\alpha,\beta)=-\alpha b(\sigma(s))+\beta a(\sigma(s))$.
The geometric meaning of the two differentials is now completely explicit: The first differential vanishes precisely when $s\in\ell_{p,q}$, while the second differential vanishes precisely when $\sigma(s)\in V(a,b)$.

The following argument is standard in the study of Sklyanin algebras, showing $\ell^\sharp:=V(a,b)=\ell_{p+\tau,q+\tau}$.
We have $V(a,b)=\mathbb{P}((\kk a+\kk b)^\perp)$.
By the computation in the proof of \cite[Proposition~4.6]{LS93}, $va\in uA_1$ gives $a(\sigma^{-1}(p))=a(\sigma^{-1}(q))=0$.
Similarly, $ub\in vA_1$ gives $b(\sigma^{-1}(p))=b(\sigma^{-1}(q))=0$.
Consequently, when $p\neq q$, $\kk a+\kk b\subseteq U_{\sigma^{-1}(p)}\cap U_{\sigma^{-1}(q)}$.
Since $a,b$ are linearly independent and $\dim_{\kk}(U_{\sigma^{-1}(p)}\cap U_{\sigma^{-1}(q)})=2$, we obtain $\kk a+\kk b=U_{\sigma^{-1}(p)}\cap U_{\sigma^{-1}(q)}$.
Therefore we obtain the result.

Therefore
\begin{equation*}
(\dim\operatorname{Hom},\dim\operatorname{Ext}^1,\dim\operatorname{Ext}^2)=(1,1,0)\cdot\mathbf{1}_{\{s\in\ell_{p,q}\}}+(0,1,1)\cdot\mathbf{1}_{\{s\in\ell_{p+2\tau,q+2\tau}\}}.
\end{equation*}
The first term equality could be seen as an implication of \cite[Remark following Lemma~5.3, p.~74]{LS93}, although written in a different language.
The author has not found the higher $\operatorname{Ext}$ computations in the literature.

When $s\in\Sigma$, a similar argument shows that the two differentials vanish under the respective conditions: $\delta^0=0$ if and only if $p+q=\omega_i$, and $\delta^1=0$ if and only if $p+q+2\tau=\omega_i$.
Consequently, the dimensions are $(\dim\operatorname{Hom},\dim\operatorname{Ext}^1,
\dim\operatorname{Ext}^2)=(1,1,0)\mathbf{1}_{p+q=\omega_i}+(0,1,1)\mathbf{1}_{p+q+2\tau=\omega_i}$.
See \cite[Remark 1 following Lemma 5.3, p. 74]{LS93} for information about the exceptional points.
\end{example}

\begin{example}[Lines and fat points on noncommutative quadrics]\label{Example_FatPoint}
Let $\kk=\mathbb{C}$ and let $S$ be the homogenization of $U(\mathfrak{sl}_2(\kk))$.
It is generated in degree $1$ by $e,f,h,t$, where $t$ is central and $ef-fe=ht$, $he-eh=2et$, $hf-fh=-2ft$.
The algebra $S$ is a Noetherian AS-regular domain of global dimension $4$ with Hilbert series $(1-s)^{-4}$ and center $\kk[\Omega,t]$, where $\Omega=h^2+2ef+2fe$ is the homogenized Casimir element (see \cite[\S~2]{LBS93}).
Fix an integer $n\geq0$. Let
\begin{equation*}
A=S/(\Omega-n(n+2)t^2)
\end{equation*}
and $Q=\operatorname{proj}A$.
By \cite[\S~2.8]{SVdB13}, $S$ is Koszul, $A$ is Gorenstein of depth $3$ and satisfies condition $\chi$, and the cohomological dimension of $Q$ is $2$.
Since $\Omega-n(n+2)t^2$ is a central regular element of degree $2$, $A$ is AS--Gorenstein of injective dimension $3$ and AS index $2$.
Moreover, $H_A(s)=(1-s^2)H_S(s)=(1+s)/(1-s)^3$.
Since $H_A(s)^{-1}$ is not a polynomial, the projective dimension of $\kk$ is infinite.

Fix an integer $n\geq0$. Let $V(n)$ be the $(n+1)$-dimensional irreducible right $U(\mathfrak{sl}_2(\kk))$-module with basis $v_0,\ldots,v_n$ and action $v_je=v_{j+1}$, $v_jf=j(n-j+1)v_{j-1}$, and $v_jh=(n-2j)v_j$, where $v_{-1}=v_{n+1}=0$.
Let $F_n=V(n)\otimes\kk[t]$ with $V(n)$ in degree $0$ and $(vt^i)x=(vx)t^{i+1}$ for $x=e,f,h$.
Since $\Omega=h^2+2ht+4fe$ and $v_0f=0$, we have $v_0\Omega=n(n+2)v_0t^2$.
Since $\Omega$ is central, $v_0e^j=v_jt^j$ and $t$ is regular on $F_n$, we obtain $F_n(\Omega-n(n+2)t^2)=0$.
Thus $F_n$ is a graded right module over $A$ and $\pi F_n$ is a fat point of multiplicity $n+1$.
Multiplication by $t$ induces an isomorphism $\pi F_n\cong\pi F_n(1)$.

For $\lambda\in\{n,-n-2\}$, we have $\Omega-n(n+2)t^2=4fe+(h-\lambda t)(h+(\lambda+2)t)$.
Thus the right line module
\begin{equation*}
L_\lambda=S/(fS+(h-\lambda t)S)\cong A/(fA+(h-\lambda t)A)
\end{equation*}
is a module over $A$.
These are the right module version of the homogenized Verma modules of Le Bruyn and Smith \cite[Theorem~2 and \S~3]{LBS93}.
The corresponding exact sequence in $\operatorname{qgr}(A)$ is
\begin{equation}\label{Eq_FatPointVerma}
0\to\pi L_{-n-2}(-n-1)
\xrightarrow{e^{n+1}\cdot}\pi L_n
\xrightarrow{1\mapsto v_0}\pi F_n\to0.
\end{equation}
Indeed, $L_\lambda$ has a PBW basis $\{e^at^b:a,b\geq0\}$.
The map $L_n\to F_n$ sends $e^at^b$ to $v_at^{a+b}$ for $a\leq n$ and to $0$ otherwise.
Its cokernel vanishes in degrees at least $n$, and left multiplication by $e^{n+1}$ identifies $L_{-n-2}(-n-1)$ with its kernel since $e^{n+1}f=e^{n+1}(h+(n+2)t)=0$ in $L_n$.

We first compute $\operatorname{Ext}^*_Q(\pi L_\lambda,\pi F_n)$.
Since $\Omega$ reduces to $h^2+4ef$ in $S/(t)=\kk[e,f,h]$, $t$ is regular on $A$ and $A/(t)\cong\kk[e,f,h]/(h^2+4ef)$, and $F_n/F_nt\cong\kk^{n+1}$.
By \cite[Lemma~5.1(1)--(2)]{SVdB13}, $A/(t)$ is Koszul with infinite-dimensional quadratic dual.
Since $t$ is regular on both $A$ and $F_n$, reducing the minimal resolution of $F_n$ modulo $t$ gives a minimal resolution of $\kk^{n+1}$ over $A/(t)$.
Hence $\overline{a}_i(F_n)=i$ for all $i\geq0$.

Since multiplication by $t^2$ induces an isomorphism $\pi F_n\cong\pi F_n(2)$, we take $F_n(2)$ as a representative of $\pi F_n$ so that the cutoff in Algorithm~\ref{Alg_RHomDC} is
\begin{equation*}
\max_{0\leq i\leq3}\{\overline a_i(F_n(2))\}-\min_{0\leq i\leq3}\{\underline a_0(\operatorname{Ext}^i_A(\kk,A)^\vee)\}+1=1-2+1=0.
\end{equation*}
Thus it suffices to find the minimal resolution of $(L_\lambda)_{\geq0}=L_\lambda$.

By \cite[Proposition~7.2(2), p.~840]{SVdB13}, the $i$-th term is $A(-i)^2$ for every $i\geq1$.
Indeed, let
\begin{equation*}
D_\lambda=\begin{pmatrix}
-h+(\lambda+2)t&4e\\
f&h+(\lambda+2)t
\end{pmatrix},
\end{equation*}
then the minimal resolution of $L_\lambda$ over $A$ is
\begin{equation*}
\cdots\xrightarrow{D_\lambda\cdot}A(-3)^2\xrightarrow{D_{-\lambda-2}\cdot}A(-2)^2\xrightarrow{D_\lambda\cdot}A(-1)^2\xrightarrow{\begin{pmatrix}f&h-\lambda t\end{pmatrix}\cdot}A\to L_\lambda\longrightarrow0.
\end{equation*}
At each step the two columns of $D_\lambda$ or $D_{-\lambda-2}$ are linearly independent over $\kk$ and hence form a basis of the linear syzygies.

Applying $\operatorname{Hom}_A(-,F_n(2))_0$, we obtain
\begin{equation*}
0\longrightarrow (F_n)_2
\xrightarrow{\delta^0}(F_n)_3^2
\xrightarrow{\cdot D_\lambda}(F_n)_4^2
\xrightarrow{\cdot D_{-\lambda-2}}(F_n)_5^2
\xrightarrow{\cdot D_\lambda}\cdots,
\end{equation*}
where $\delta^0(v)=(vf,v(h-\lambda t))$ and the rank of $\delta^0$ is $n$ when $\lambda=n$ and $n+1$ when $\lambda=-n-2$.
Since multiplication by $t$ induces an isomorphism $(F_n)_i\cong(F_n)_{i+1}$ for every $i\geq0$, we identify all these homogeneous components.
Notice $D_\lambda^2=2(\lambda+1)D_\lambda$, $\operatorname{rank}D_\lambda$ is $n+2$ when $\lambda=n$, and is $n$ when $\lambda=-n-2$.
Taking cohomology we obtain
\begin{equation*}
(\dim\operatorname{Hom},\dim\operatorname{Ext}^1,
\dim\operatorname{Ext}^2)
=(1,0,0)\mathbf{1}_{\{\lambda=n\}}
+(0,1,0)\mathbf{1}_{\{\lambda=-n-2\}}.
\end{equation*}
Since $\pi F_n(n+1)\cong\pi F_n$, applying $\operatorname{Hom}_Q(-,\pi F_n)$ to \eqref{Eq_FatPointVerma} gives
\begin{equation*}
(\dim\operatorname{Hom}_Q(\pi F_n,\pi F_n),\dim\operatorname{Ext}^1_Q(\pi F_n,\pi F_n),\dim\operatorname{Ext}^2_Q(\pi F_n,\pi F_n))=(1,0,1).
\end{equation*}
In particular, $\pi F_n$ is rigid and its self-intersection is
\begin{equation*}
[\pi F_n]\cdot[\pi F_n]=-\sum_{i=0}^2(-1)^i\dim_\kk\operatorname{Ext}^i_Q(\pi F_n,\pi F_n)=-2,
\end{equation*}
recovering the observation in \cite[\S~10.6]{SVdB13}.
\end{example}

\appendix

\section*{Acknowledgement}

The author would like to thank Prof. Xingting Wang for helpful discussions, and for mentioning the notion of Sklyanin algebra.
The author would also like to thank Isaac Goldberg for introducing an early version of  Example~\ref{Example_FatPoint}, and Prof. Paul Smith for pointing him to \cite{SVdB13}, which inspired the present example.

\subsection*{Use of generative AI}

Large language models\footnote{The author has opted not to identify the specific models used here, for reasons similar to those given in \cite[Footnote 3]{K26}} were used in the preparation of this manuscript
to locate relevant literature,
to perform complicated computations,
to check mathematical contents,
and to assist with copyediting and LaTeX typesetting.
They are used in Section~\ref{Sec_Ex} for computing and checking the examples.
The structure of the paper and the mathematical content before Section~\ref{Sec_Ex} were developed by the author, who used large language models in these sections primarily to check grammar and mathematical correctness.
The author reviewed and revised the resulting text and is responsible for all mathematical statements and proofs.

\end{document}